\documentclass[sn-mathphys-num]{sn-jnl}% Math and Physical Sciences Author Year Reference Style
\usepackage{cancel}

\usepackage{setspace}
\usepackage{parskip} % bỏ thụt đầu dòng và thêm khoảng cách giữa đoạn
\usepackage{multirow}%
\usepackage{amsthm}%
\usepackage{mathrsfs}%
\usepackage[title]{appendix}%
\usepackage{xcolor}%
\usepackage{textcomp}%
\usepackage{manyfoot}%
\usepackage{booktabs}%
\usepackage{listings}%
\usepackage{lmodern}
\usepackage{placeins}
\usepackage{graphicx}
\usepackage{amsmath,amsfonts,amssymb,mathtools,amsthm}
\usepackage{url}
\usepackage{comment}
\usepackage{color}
\usepackage{float}
\usepackage[shortlabels]{enumitem}
\usepackage{multirow}
\usepackage{diagbox}
\usepackage{hyperref}
\usepackage[noabbrev,capitalise]{cleveref}

\usepackage{epstopdf}
\usepackage[normalem]{ulem}

\usepackage{algorithm}
\usepackage{algorithmic}
\usepackage{tabularray}
\UseTblrLibrary{varwidth}
\DefTblrTemplate{caption-tag}{default}{\textbf{Table\hspace{0.25em}\thetable}}
\DefTblrTemplate{caption-sep}{default}{:\enskip}
\def\argmin{\mathop{\rm argmin}\nolimits}

\def\tto{\;{\lower 1pt \hbox{$\rightarrow$}}\kern -10pt
	\hbox{\raise 2pt \hbox{$\rightarrow$}}\;}

\newtheorem{theorem}{Theorem}[section]
\newtheorem{proposition}[theorem]{Proposition}
\newtheorem{lemma}[theorem]{Lemma}
\newtheorem{corollary}[theorem]{Corollary}

\theoremstyle{definition}
\newtheorem{definition}[theorem]{Definition}
\newtheorem{example}[theorem]{Example}

\newtheorem{remark}[theorem]{Remark}

\newcommand\blfootnote[1]{%
	\begingroup
	\renewcommand\thefootnote{}\footnote{#1}%
	\addtocounter{footnote}{-1}%
	\endgroup
}
\begin{document}
	
	\title[k-center Problems]{Generalized $k$-Center Problems with Product Constraints: Solution Set Characterizations and Proximal Algorithms}

	\author[1,2]{V. S. T. Long} \email{vstlong@hcmus.edu.vn}


	\affil[1]{\orgdiv{Faculty of Mathematics and Computer Science}, \orgname{University of Science}, \orgaddress{\city{Ho Chi Minh City}, \country{Vietnam}}}
	
	\affil[2]{\orgname{Vietnam National University}, \orgaddress{\city{Ho Chi Minh City}, \country{Vietnam}}}

	
	\abstract{
We study generalized $k$-center problems in which distances are measured by Minkowski gauge functions and each center is constrained to a prescribed nonempty closed set. We first represent the exact and approximate solution sets as finite unions of Cartesian products. This representation yields existence of solutions and characterizations of compactness and uniqueness without boundedness or convexity assumptions on the component constraint sets. We also establish metric well-setness even when the solution set is unbounded and show that Tykhonov well-posedness is equivalent to uniqueness. Linear and H\"older error bounds near the optimal value are established under polyhedrality and semialgebraicity assumptions, respectively. For convex component constraint sets, we investigate primal--dual relations via Toland--Singer duality and propose two proximal location--allocation algorithms. We prove whole-sequence convergence for both algorithms, local optimality of the limit of the enhanced algorithm and finite termination in the polyhedral case under exact arithmetic. Finally, numerical experiments illustrate their behavior and the trade-off between solution quality and computational effort.
	} 
		
	
	
	\maketitle 
	\noindent\blfootnote{\textbf{To \textit{Smooth River}--an unfinished love.}}
	
	\section{Introduction and problem formulation}
	
	The $k$-center problem is a fundamental minimax model in location theory and data clustering. Unlike the multi-source Weber problem, which minimizes the aggregate cost of serving demand points, the $k$-center problem seeks to minimize the largest distance from a demand point to its nearest center. The minimax structure is particularly relevant in applications where the worst-case service cost is of primary concern; see, e.g., \cite{Aggarwal2014,Jain2010,LNSYkcenter}.
	
	Generalized location problems involving Minkowski gauge functions have received considerable attention from both theoretical and computational perspectives; see \cite{mordukhovich2011applications,NamAnRectorSun2014,Nam2017,LNTV,HLNY}. Related qualitative properties of clustering and multi-source Weber problems have been investigated in \cite{cuong2020qualitative,cuong2023global,Cuong2024,CTWYOptim}. Constrained location models have also been studied in \cite{Gunther2016,Nam2018,JiangEtAl2020}. For generalized $k$-center problems, Long et al. \cite{LNSYkcenter} established several fundamental properties of global and local solutions in the unconstrained setting.
	
	The present paper focuses on generalized $k$-center problems with product constraint sets. A distinctive feature of the minimax objective is that its sublevel sets admit a representation as finite unions of Cartesian products associated with ordered partitions of the demand points. Exploiting this representation, we characterize compactness of the approximate solution sets through the optimal values of problems obtained by removing individual centers. We also characterize uniqueness, establish metric well-setness and investigate Tykhonov well-posedness. Linear and H\"older error bounds are obtained under polyhedrality and semialgebraicity assumptions, respectively.
	
	For convex component constraint sets, we further investigate a Toland--Singer dual formulation and establish relationships between the exact and approximate solution sets of the primal and dual problems. The partition representation also leads to two proximal location--allocation algorithms. We establish whole-sequence convergence for both algorithms, local optimality for the enhanced algorithm and finite termination in the polyhedral case under exact arithmetic. Numerical experiments illustrate the behavior of the proposed algorithms.
	
Before presenting the mathematical formulation of our problem, we give an example illustrating the importance of the product structure of the constraint set.

\begin{example} \label{ex1}
	Let $n=1$, $m=k=2$ and $A=\{0,2\}$. Consider the constraint set
	\[
	C=\{(x^1,x^2)\in\mathbb R^2\mid x^1\leq-4,\; x^2\geq 3+e^{x^1}\}.
	\]
	Clearly, $C$ is a nonempty closed convex set. The constrained $k$-center problem under consideration is
	\[
	\inf_{x\in C}\left\{
	f(x)=\max_{a\in A}\min\{|x^1-a|,\;|x^2-a|\}
	\right\}.
	\]
	For every $x=(x^1,x^2)\in C$, since $|x^1|\geq 4$ and $x^2>3$, we have
	\begin{equation}\label{f1}
		f(x)\geq\min\{|x^1|,\;|x^2|\}>3.
	\end{equation}
	On the other hand, for every $t\geq 4$, the point $x_t=(-t,3+e^{-t})$ belongs to $C$. Direct computation gives
	\begin{equation}\label{f2}
		\begin{aligned}
			f(x_t)
			&=\max\{\min\{t,3+e^{-t}\},\;\min\{t+2,1+e^{-t}\}\}\\
			&=3+e^{-t}.
		\end{aligned}
	\end{equation}
	Letting $t\to+\infty$ in \eqref{f2} and taking into account \eqref{f1}, we obtain
	\begin{equation}\label{f3}
		\inf_{x\in C}f(x)=3.
	\end{equation}
	However, by \eqref{f1}, the infimum is not attained. Hence the problem has no solution.
\end{example}

\begin{remark}
	Example~\ref{ex1} shows that the nonemptiness, closedness and convexity of the constraint set do not guarantee the existence of a solution to a constrained $k$-center problem. As shown in the next section, the product structure of the constraint set ensures existence of solutions even without convexity of the component constraint sets.
\end{remark}

	We use the following notation throughout the paper. For any positive integer $d$, the inner product and the norm in $\mathbb R^d$ are given by
	\[
	\langle x,y\rangle=\sum_{i=1}^d x_i y_i
	\quad\text{and}\quad
	\|x\|=\sqrt{\langle x,x\rangle},
	\]
	respectively. Given $c\in\mathbb R^d$ and $R\geq 0$, we denote the closed and open balls with center $c$ and radius $R$ by $\mathbb B[c;R]$ and $\mathbb B(c;R)$, respectively. For simplicity, the closed unit ball in $\mathbb R^d$ is denoted by $\mathbb B$.
	
	We identify $(\mathbb R^n)^k$ with $\mathbb R^{nk}$. Thus, for any $x=(x^1,\ldots,x^k)$ and $y=(y^1,\ldots,y^k)$ in $(\mathbb R^n)^k$, one has
	\[
	\|x-y\|=\left(\sum_{j=1}^k\|x^j-y^j\|^2\right)^{1/2}.
	\]
	By convention, we set $\inf\emptyset=+\infty$ and take the sum over an empty index set to be zero.
	
	Instead of using the Euclidean distance in the $k$-center problem, we consider a more general setting based on the following notion.
	
	\begin{definition}\label{rho_definition}
		Let $F$ be a compact convex set in $\mathbb R^n$ with $0\in\operatorname{int}F$. The \emph{Minkowski gauge function} associated with $F$ is the function $\rho_F:\mathbb R^n\to\mathbb R$ defined by
		\begin{equation}\label{gauge}
			\rho_F(x)=\inf\{t\geq 0\mid x\in tF\}.
		\end{equation}
	\end{definition}
	
	Let $A=\{a^1,\ldots,a^m\}$ be a set of $m$ distinct demand points in $\mathbb R^n$ and let $k$ be the number of centers to be located, where $m$ and $k$ are positive integers. For convenience, we put 
	$$I=\{1,\ldots,m\}\textrm{ and }J=\{1,\ldots,k\}.$$
	For each $j\in J$, let $C^j$ be a nonempty closed subset of $\mathbb R^n$ in which the center $x^j$ is to be located. The set of all feasible configurations of the $k$ centers is thus given by
	\begin{equation}\label{product_constraint}
		C=C^1\times\cdots\times C^k.
	\end{equation}
	
	\begin{remark}\label{Cclosed}
		The set $C$ in \eqref{product_constraint} is nonempty and closed in $\mathbb R^{nk}$ because the sets $C^j$, $j\in J$, are nonempty and closed; see, e.g., \cite[Theorem~19.6]{munkres2000topology}.
	\end{remark}
	
	For a configuration $x=(x^1,\ldots,x^k)\in\mathbb R^{nk}$, the cost of serving a demand point $a^i$ by its nearest center is measured by
	\[
	\min_{j\in J}\rho_F(x^j-a^i).
	\]
	Here the order of the arguments in the gauge is relevant because $F$ need not be symmetric about the origin. We define $f:\mathbb R^{nk}\to\mathbb R$ by $f(x)=\max_{i\in I}\min_{j\in J}\rho_F(x^j-a^i)$ and seek a feasible configuration that minimizes this worst-case cost. This leads to the following optimization problem:
	\begin{equation}\label{problem_general_constraint}
		\min_{x\in C}
		\left\{
		f(x)=\max_{i\in I}\min_{j\in J}\rho_F(x^j-a^i)
		\right\}.
	\end{equation}
	
	Let 
	\begin{equation}\label{alpha}
		\alpha=\inf_{x\in C}f(x).
	\end{equation}
	Given any $\varepsilon\geq 0$, we say that $y\in C$ is an $\varepsilon$-solution of problem \eqref{problem_general_constraint} if $$f(y)\leq\alpha+\varepsilon.$$ The set of all such points is denoted by $S_\varepsilon$, i.e.,
	\begin{equation}\label{solutionepsilon}
		S_\varepsilon=\{y\in C\mid f(y)\leq\alpha+\varepsilon\}.
	\end{equation}
	In particular, we denote the exact solution set $S_0$ by $S$.
	
	\begin{remark}
		\begin{enumerate}[{\rm (i)}]
			\item When $F=\mathbb B$, we have $\rho_F(x)=\|x\|$ for all $x\in\mathbb R^n$. Thus, problem \eqref{problem_general_constraint} includes the Euclidean $k$-center problem with product constraint sets as a special case.
			
			\item When $C^j=\mathbb R^n$ for all $j\in J$, we recover the generalized $k$-center problem investigated in \cite{LNSYkcenter}.
		\end{enumerate}
	\end{remark}
	
	The remainder of the paper is organized as follows. In Section~\ref{sect2}, we address the existence, compactness and uniqueness of solutions to problem \eqref{problem_general_constraint}. Metric well-setness, Tykhonov well-posedness and error bounds are considered in Section~\ref{sect3}. In Section~\ref{sect4}, we establish a Toland--Singer duality result and study the relationships between the solutions of the primal and dual problems. Two numerical algorithms for solving problem \eqref{problem_general_constraint} are developed and analyzed in Section~\ref{Sect5}. Numerical results are given in Section~\ref{sect6}. Some concluding remarks are made in the last section.
	
\section{Representation and characterizations of solution sets}
\label{sect2}
	The minimax structure of problem \eqref{problem_general_constraint} enables us to derive a representation of its approximate solution sets as finite unions of Cartesian products. This representation will serve as the basis for establishing existence of solutions and characterizing compactness and uniqueness.
	 
	 Some basic notions and results from convex and variational analysis used in our study can be found in \cite{Bauschke,mordukhovich2023easy,r,RockafellarWets1998,Hoangtuy}.
	
	\subsection{Existence of solutions and compactness of solution sets}
	Let $F$ be as in Definition~\ref{rho_definition}. Its \emph{polar set} is given by
	\[
	F^\circ=\{y\in\mathbb R^n\mid \langle y,x\rangle\leq 1\ \text{for all }x\in F\}.
	\]
	Since $F$ is compact and convex with $0\in\operatorname{int}F$, so is $F^\circ$. We put
	\[
	\|F\|=\max_{x\in F}\|x\|
	\quad\text{and}\quad
	\|F^\circ\|=\max_{y\in F^\circ}\|y\|.
	\]
	
	For later use, we recall some basic properties of the Minkowski gauge function $\rho_F$.
	
	\begin{lemma}\label{lemmarho0} {\rm (See \cite[Proposition 2.1]{colombo2004subgradient}, \cite[Lemma~4.1]{long2021new} and \cite[Theorem~6.14 and Proposition~6.18]{mordukhovich2023easy})}
		Let $\rho_F$ be the Minkowski gauge function defined in \eqref{gauge}. Then the following properties hold:
		\begin{enumerate}
			\item [{\rm (i)}] $\rho_F(\alpha x) =\alpha\rho_F(x)$ for all $\alpha \geq0$,  $x\in \mathbb{R}^n$.
			\item [{\rm (ii)}] $\rho_F(x+y)\leq \rho_F(x)+\rho_F(y)$ for all $x,y\in \mathbb{R}^n$.
			\item [{\rm (iii)}] $\rho_F(x)=0\;\text{ if and only if }\; x=0.$
			\item [{\rm (iv)}]  $\rho_F$ is $\|F^\circ\|$-Lipschitz continuous on $\mathbb{R}^n$.
			\item [{\rm (v)}] $x\in \operatorname{bd} F$ if and only if $\rho_F(x)=1$, 	where \(\operatorname{bd}F\) denotes the boundary of \(F\).  
			\item [{\rm (vi)}] $\rho_{F^\circ}(v)=\max\limits_{u\in F}\langle v,u\rangle$ for all $v\in \mathbb{R}^n.$
			\item [{\rm (vii)}] $\dfrac{\rho_F(x)}{\|F^\circ\|}\leq \|x\|\leq \|F\|\rho_F(x)$ for all $x\in\mathbb{R}^n.$
			\item [{\rm (viii)}] $\rho_F (x)\leq \|F\|\|F^{\circ}\|\rho_F(-x)$ for all $x\in \mathbb{R}^n$.
		\end{enumerate}
	\end{lemma}

	We first give a representation of the objective function $f$ in \eqref{problem_general_constraint} that will be useful in our study.
	Let~$\mathcal P$ denote the family of all ordered partitions $P=(I_1,\ldots,I_k)$ of $I$, that is,
	\[
	I=\bigcup_{j\in J}I_j
	\quad\text{and}\quad
	I_j\cap I_l=\emptyset\quad\text{whenever }j\ne l.
	\]
	Here, some of the sets $I_j$ may be empty. For each $P\in\mathcal P$ and $j\in J$, define the function $\varphi_{P,j}:\mathbb R^n\to\mathbb R$ by
	\begin{equation}\label{f8}
		\varphi_{P,j}(z)=
		\begin{cases}
			\displaystyle\max_{i\in I_j}\rho_F(z-a^i) & \text{if }I_j\ne\emptyset,\\
			0 & \text{if }I_j=\emptyset.
		\end{cases}
	\end{equation}
	We associate with each $P\in\mathcal P$ the function $f_P:\mathbb R^{nk}\to\mathbb R$ given by
	\begin{equation}\label{f9}
		f_P(x)=\max_{j\in J}\varphi_{P,j}(x^j).
	\end{equation}
	
	\begin{lemma}\label{lemma_f10}
		The functions $f_P$, $P\in\mathcal P$, are continuous and convex. Moreover, for every $x\in\mathbb R^{nk}$, one has
		\begin{equation}\label{f10}
			f(x)=\min_{P\in\mathcal P}f_P(x).
		\end{equation}
	\end{lemma}
	\begin{proof}
		By Lemma~\ref{lemmarho0}(i) and (ii), $\rho_F$ is convex on $\mathbb R^n$. Moreover, by Lemma~\ref{lemmarho0}(iv), $\rho_F$ is continuous on $\mathbb R^n$. Hence, by \eqref{f8}, $\varphi_{P,j}$ is continuous and convex on $\mathbb R^n$ for every $P\in\mathcal P$ and $j\in J$. This together with \eqref{f9} implies that $f_P$ is continuous and convex on $\mathbb R^{nk}$ for every $P\in\mathcal P$.
		Fix any $x\in\mathbb R^{nk}$ and $P=(I_1,\ldots,I_k)\in\mathcal P$. For each $i\in I$, there exists a unique $j\in J$ such that $i\in I_j$. Hence
		\[
		\min_{l\in J}\rho_F(x^l-a^i)
		\leq\rho_F(x^j-a^i)
		\leq\varphi_{P,j}(x^j)
		\leq f_P(x).
		\]
		Taking the maximum over $i\in I$ and then the minimum over $P\in\mathcal P$, we get
		\begin{equation}\label{f11}
			f(x)\leq\min_{P\in\mathcal P}f_P(x).
		\end{equation}
		On the other hand, for each $i\in I$, choose an index $j_i\in J$ such that
		\[
		\rho_F(x^{j_i}-a^i)=\min_{j\in J}\rho_F(x^j-a^i).
		\]
		For each $j\in J$, put
		\[
		\bar I_j=\{i\in I\mid j_i=j\}.
		\]
		Clearly, $\bar P=(\bar I_1,\ldots,\bar I_k)\in\mathcal P$. By \eqref{f8} and \eqref{f9}, we have
		\[
		\begin{aligned}
			f_{\bar P}(x)
			&=\max_{j\in J}\varphi_{\bar P,j}(x^j)\\
			&=\max_{i\in I}\rho_F(x^{j_i}-a^i)\\
			&=\max_{i\in I}\min_{j\in J}\rho_F(x^j-a^i)=f(x),
		\end{aligned}
		\]
		which yields 
		\[
		\min_{P\in\mathcal P}f_P(x)\leq f(x).
		\]
		Combining this with \eqref{f11} gives \eqref{f10}. The proof is complete.
	\end{proof}

	For each $P\in\mathcal P$ and $j\in J$, put
	\begin{equation}\label{f8_value}
		\alpha_{P,j}=\inf_{z\in C^j}\varphi_{P,j}(z)
		\quad\text{and}\quad
		\alpha_P=\max_{j\in J}\alpha_{P,j},
	\end{equation}
	where $\varphi_{P,j}$ is defined by~\eqref{f8}.
	Given any $t\geq 0$, we set
	\begin{equation}\label{f8_level}
		D_{P,j}(t)=\{z\in C^j\mid\varphi_{P,j}(z)\leq t\}.
	\end{equation}
	Note that if $I_j=\emptyset$, then it follows from~\eqref{f8} that $\alpha_{P,j}=0$, and hence $D_{P,j}(t)=C^j$ for every $t\geq 0$.
	
	We are now in a position to establish the existence of solutions to problem \eqref{problem_general_constraint} and give a representation of its $\varepsilon$-solution sets.
	
	\begin{theorem}\label{thm_existence_product_closed}
		The exact solution set $S$ of problem \eqref{problem_general_constraint} is nonempty and closed. Moreover,
		\begin{equation}\label{key5}
			\alpha=\min_{x\in C}f(x)=\min_{P\in\mathcal P}\alpha_P,
		\end{equation}
		where $\alpha$ is defined by \eqref{alpha}, and for every $\varepsilon\geq 0$, one has
		\begin{equation}\label{f17}
			S_\varepsilon=
			\bigcup_{\substack{P\in\mathcal P\\\alpha_P\leq\alpha+\varepsilon}}
			\left(D_{P,1}(\alpha+\varepsilon)\times\cdots\times D_{P,k}(\alpha+\varepsilon)\right).
		\end{equation}
	\end{theorem}
	\begin{proof}
		Fix any $P=(I_1,\ldots,I_k)\in\mathcal P$. We first show that for every $j\in J$, there exists $\bar x^j\in C^j$ such that
		\begin{equation}\label{f8_attainment}
			\varphi_{P,j}(\bar x^j)=\alpha_{P,j},
		\end{equation}
		where $\alpha_{P,j}$ is defined by \eqref{f8_value}.
		If $I_j=\emptyset$, then \eqref{f8_attainment} holds for any $\bar x^j\in C^j$. Suppose that $I_j\ne\emptyset$. Choose any $i\in I_j$. By \eqref{f8} and Lemma~\ref{lemmarho0}(vii), for every $z\in\mathbb R^n$, we have
		\[
		\varphi_{P,j}(z)\geq\rho_F(z-a^i)
		\geq\frac{\|z-a^i\|}{\|F\|}
		\geq\frac{\|z\|-\|a^i\|}{\|F\|}.
		\]
		It follows that $\varphi_{P,j}$ is coercive. Moreover, since $\varphi_{P,j}$ is continuous and $C^j$ is nonempty and closed, there exists $\bar x^j\in C^j$ satisfying \eqref{f8_attainment} (see \cite[p.~87]{Hoangtuy}).
		Put $\bar x=(\bar x^1,\ldots,\bar x^k)$. By the product structure of $C$, we have $\bar x\in C$. In view of \eqref{f9}, \eqref{f8_value} and \eqref{f8_attainment}, we get
		\[
		f_P(\bar x)=\max_{j\in J}\varphi_{P,j}(\bar x^j)
		=\max_{j\in J}\alpha_{P,j}=\alpha_P.
		\]
		On the other hand, for every $x\in C$, it follows from~\eqref{f8_value} that
		\[
		f_P(x)=\max_{j\in J}\varphi_{P,j}(x^j)
		\geq\max_{j\in J}\alpha_{P,j}=\alpha_P.
		\]
		Consequently,
		\begin{equation}\label{f19}
			\min_{x\in C}f_P(x)=\alpha_P
			\quad\text{for every }P\in\mathcal P.
		\end{equation}
		
		Since $\mathcal P$ is finite, there exists $\bar P\in\mathcal P$ such that
		\[
		\alpha_{\bar P}=\min_{P\in\mathcal P}\alpha_P.
		\]
		By \eqref{f19}, there exists $\widehat x\in C$ such that $f_{\bar P}(\widehat x)=\alpha_{\bar P}$. Using \eqref{f10} and \eqref{f19}, for every $x\in C$, we get
		\[
		f(x)=\min_{P\in\mathcal P}f_P(x)
		\geq\min_{P\in\mathcal P}\alpha_P
		=\alpha_{\bar P}=f_{\bar P}(\widehat x)
		\geq f(\widehat x).
		\]
		Thus $\widehat x\in S$ and \eqref{key5} holds. The closedness of $S$ follows from the continuity of $f$ and the closedness of $C$.
		
		It remains to prove \eqref{f17}. Fix any $\varepsilon\geq 0$. By \eqref{solutionepsilon} and \eqref{f10}, we have
		\[
		\begin{aligned}
			S_\varepsilon
			&=\{x\in C\mid f(x)\leq\alpha+\varepsilon\}\\
			&=\bigcup_{P\in\mathcal P}\{x\in C\mid f_P(x)\leq\alpha+\varepsilon\}\\
			&=\bigcup_{P\in\mathcal P}
			\left(D_{P,1}(\alpha+\varepsilon)\times\cdots\times D_{P,k}(\alpha+\varepsilon)\right),
		\end{aligned}
		\]
		where the last equality follows from \eqref{f9}, \eqref{f8_level} and the fact that $C=C^1\times\cdots\times C^k$. By \eqref{f19}, the set $\{x\in C\mid f_P(x)\leq\alpha+\varepsilon\}$ is nonempty if and only if $\alpha_P\leq\alpha+\varepsilon$. Hence \eqref{f17} holds, which completes the proof.
	\end{proof}

	\begin{remark}
		\begin{enumerate}[{\rm (i)}]
			\item When $C=\mathbb R^{nk}$, the first assertion of Theorem~\ref{thm_existence_product_closed} reduces to \cite[Theorem~2.1]{LNSYkcenter}. Moreover, the proof given here is based on a different approach.
			
			\item Taking $\varepsilon=0$ in \eqref{f17}, we obtain
			\begin{equation}\label{exact_solution_representation}
				S=\bigcup_{\substack{P\in\mathcal P\\\alpha_P=\alpha}}
				\left(D_{P,1}(\alpha)\times\cdots\times D_{P,k}(\alpha)\right).
			\end{equation}
			This representation will be used in our subsequent analysis of the compactness and uniqueness of solutions to problem \eqref{problem_general_constraint}.		
		\end{enumerate}
	\end{remark}

	The closedness of the exact solution set established in Theorem~\ref{thm_existence_product_closed} does not imply its compactness. This has already been observed in the unconstrained case; see \cite[Example~2.1]{LNSYkcenter}. The following example illustrates that it also occurs in the presence of product constraint sets.
	
	\begin{example}
		Let $n=1$, $k=2$, $A=\{0,1\}$ and $F=[-1,1]$. Then
		\[
		\rho_F(t)=|t|,\quad t\in\mathbb R.
		\]
		Let $C=C^1\times C^2$, where $C^1=\{0\}$ and $C^2=[2,\infty)$.
		For any $x=(0,t)\in C$, we have
		\[
		\begin{aligned}
			f(0,t)
			&=\max\big\{\min\{|0-0|,|t-0|\},\
			\min\{|0-1|,|t-1|\}\big\}\\
			&=\max\{0,1\}=1.
		\end{aligned}
		\]
		Consequently,
		\[
		S=C=\{0\}\times[2,\infty).
		\]
		Thus, $S$ is closed but not compact.
	\end{example}

	We now characterize the compactness of the $\varepsilon$-solution sets of problem \eqref{problem_general_constraint} by using the representation in~\eqref{f17}.
	
	\begin{proposition}\label{thm_compact_epsilon_solution_set}
		Let $\varepsilon\geq 0$. The set $S_\varepsilon$ is compact if and only if for every $P=(I_1,\ldots,I_k)\in\mathcal P$ satisfying $\alpha_P\leq\alpha+\varepsilon$, the set $I_j$ is nonempty whenever $C^j$ is unbounded.
	\end{proposition}
	\begin{proof}
		By \eqref{f17}, we have
		\[
		S_\varepsilon=
		\bigcup_{\substack{P\in\mathcal P\\\alpha_P\leq\alpha+\varepsilon}}
		\left(D_{P,1}(\alpha+\varepsilon)\times\cdots\times D_{P,k}(\alpha+\varepsilon)\right).
		\]
		For every $P\in\mathcal P$ satisfying $\alpha_P\leq\alpha+\varepsilon$, the sets $D_{P,j}(\alpha+\varepsilon)$, $j\in J$, are nonempty and closed.
		
		Suppose first that $S_\varepsilon$ is compact. Fix any $P=(I_1,\ldots,I_k)\in\mathcal P$ satisfying $\alpha_P\leq\alpha+\varepsilon$. Since
		\[
		D_{P,1}(\alpha+\varepsilon)\times\cdots\times D_{P,k}(\alpha+\varepsilon)\subset S_\varepsilon
		\]
		and all the factors in the above product are nonempty, the set $D_{P,j}(\alpha+\varepsilon)$ is bounded for every $j\in J$. If $C^j$ is unbounded and $I_j=\emptyset$, then $\varphi_{P,j}\equiv 0$. Since $\alpha+\varepsilon\geq 0$, we have $D_{P,j}(\alpha+\varepsilon)=C^j$, a contradiction.
		
		Conversely, suppose that the stated condition holds. Fix any $P=(I_1,\ldots,I_k)\in\mathcal P$ satisfying $\alpha_P\leq\alpha+\varepsilon$ and any $j\in J$. If $C^j$ is bounded, then $D_{P,j}(\alpha+\varepsilon)$ is compact, being a closed subset of the compact set $C^j$. If $C^j$ is unbounded, then $I_j\ne\emptyset$ by our assumption. Choose any $i\in I_j$. For every $z\in D_{P,j}(\alpha+\varepsilon)$, we have
		\[
		\rho_F(z-a^i)\leq\varphi_{P,j}(z)\leq\alpha+\varepsilon.
		\]
		By Lemma~\ref{lemmarho0}(vii), this implies that
		\[
		\|z-a^i\|\leq\|F\|(\alpha+\varepsilon).
		\]
		Hence $D_{P,j}(\alpha+\varepsilon)$ is bounded and thus compact. Since $\mathcal P$ is finite, it follows from \eqref{f17} that $S_\varepsilon$ is a finite union of finite products of compact sets. Therefore, $S_\varepsilon$ is compact.
	\end{proof}

	The above characterization involves the partitions in $\mathcal P$. We next derive an equivalent characterization in terms of the optimal values of problems obtained by removing one center at a time.
	
	Suppose that $k\geq 2$. For each $j\in J$, consider the generalized $(k-1)$-center problem obtained from problem \eqref{problem_general_constraint} by removing the $j$th center and its constraint set $C^j$. Denote its optimal value by $\alpha_{-j}$, that is,
	\begin{equation}\label{reduced_problem_value}
		\alpha_{-j}=
		\min_{x\in\prod_{l\in J\setminus\{j\}}C^l}
		\left\{
		\max_{i\in I}\min_{l\in J\setminus\{j\}}\rho_F(x^l-a^i)
		\right\}.
	\end{equation}
	By Theorem~\ref{thm_existence_product_closed}, the minimum in \eqref{reduced_problem_value} is attained. Since adding a center cannot increase the optimal value, we have $\alpha\leq\alpha_{-j}$ for every $j\in J$.
	
	\begin{theorem}\label{thm_compactness_reduced_problem}
		Suppose that $k\geq 2$ and let $\varepsilon\geq 0$. The following assertions are equivalent:
		\begin{enumerate}[{\rm (i)}]
			\item $S_\varepsilon$ is compact.
			\item For every $j\in J$ such that $C^j$ is unbounded, one has
			\begin{equation}\label{compactness_reduced_condition}
				\alpha+\varepsilon<\alpha_{-j}.
			\end{equation}
		\end{enumerate}
	\end{theorem}
	\begin{proof}
		For each $j\in J$, the partitions associated with the problem in \eqref{reduced_problem_value} correspond precisely to those partitions $P=(I_1,\ldots,I_k)\in\mathcal P$ for which $I_j=\emptyset$. Therefore, by the representation of the optimal value established in the proof of Theorem~\ref{thm_existence_product_closed}, we have
		\begin{equation}\label{reduced_partition_value}
			\alpha_{-j}=
			\min_{\substack{P=(I_1,\ldots,I_k)\in\mathcal P\\I_j=\emptyset}}\alpha_P
			\quad\text{for every }j\in J.
		\end{equation}
		Suppose that (i) holds. Fix any $j\in J$ such that $C^j$ is unbounded. By Proposition~\ref{thm_compact_epsilon_solution_set}, we have $\alpha_P>\alpha+\varepsilon$ for every $P=(I_1,\ldots,I_k)\in\mathcal P$ with $I_j=\emptyset$. Since $\mathcal P$ is finite, it follows from \eqref{reduced_partition_value} that $\alpha+\varepsilon<\alpha_{-j}$. Thus (ii) holds.
		
		Conversely, suppose that (ii) holds. Fix any $P=(I_1,\ldots,I_k)\in\mathcal P$ satisfying $\alpha_P\leq\alpha+\varepsilon$. If there exists $j\in J$ such that $C^j$ is unbounded and $I_j=\emptyset$, then by \eqref{reduced_partition_value}, we have
		\[
		\alpha_{-j}\leq\alpha_P\leq\alpha+\varepsilon,
		\]
		which contradicts \eqref{compactness_reduced_condition}. Therefore, $I_j\ne\emptyset$ whenever $C^j$ is unbounded. It follows from Proposition~\ref{thm_compact_epsilon_solution_set} that $S_\varepsilon$ is compact. Thus (i) holds.
	\end{proof}
	
	\begin{remark}
		Theorem~\ref{thm_compactness_reduced_problem} extends \cite[Theorem 2.4]{LNSYkcenter} in several directions. First, it deals with generalized $k$-center problems with product constraint sets. Second, it provides a characterization of the compactness of the approximate solution sets $S_\varepsilon$ for every $\varepsilon\geq 0$, rather than that of the exact solution set alone. Third, the assumption $m>k$ imposed in \cite[Theorem 2.4]{LNSYkcenter} is no longer required. In particular, when $C^j=\mathbb R^n$ for all $j\in J$ and $\varepsilon=0$, by the symmetry of the objective function with respect to its components, the values $\alpha_{-j}$ coincide for all $j\in J$. Thus, Theorem~\ref{thm_compactness_reduced_problem} recovers \cite[Theorem 2.4]{LNSYkcenter}.
	\end{remark}
	
	Let
	\[
	J_u=\{j\in J\mid C^j\text{ is unbounded}\}.
	\]
	When $k\geq 2$, we define
	\begin{equation}\label{compactness_threshold}
		\varepsilon^*=\inf_{j\in J_u}(\alpha_{-j}-\alpha),
	\end{equation}
	with the convention that $\varepsilon^*=+\infty$ if $J_u=\emptyset$. Since $\alpha\leq\alpha_{-j}$ for every $j\in J$, we have $\varepsilon^*\geq 0$. Moreover, if $J_u\ne\emptyset$, then the infimum in \eqref{compactness_threshold} is attained because $J_u$ is finite.
	
	\begin{corollary}\label{cor_compactness_threshold}
		Suppose that $k\geq 2$. Then the following assertions hold:
		\begin{enumerate}[{\rm (i)}]
			\item For every $\varepsilon\geq 0$, the set $S_\varepsilon$ is compact if and only if $\varepsilon<\varepsilon^*$.
			
			\item The exact solution set $S$ is compact if and only if $\varepsilon^*>0$.
			
			\item If $S$ is compact, then there exists $\varepsilon_0>0$ such that $S_\varepsilon$ is compact for every $\varepsilon\in[0,\varepsilon_0]$.
		\end{enumerate}
	\end{corollary}
	\begin{proof}
		Assertion (i) follows from Theorem~\ref{thm_compactness_reduced_problem} and \eqref{compactness_threshold}. Taking $\varepsilon=0$ in (i), we obtain (ii). Finally, if $S$ is compact, then $\varepsilon^*>0$ by (ii). Choosing any $\varepsilon_0>0$ with $\varepsilon_0<\varepsilon^*$, we obtain (iii) from (i).
	\end{proof}
	
	\begin{remark}
		When $k=1$, we have
		\[
		f(x)=\max_{i\in I}\rho_F(x^1-a^i).
		\]
		It follows from Lemma~\ref{lemmarho0}(vii) that $f$ is coercive. Hence $S_\varepsilon$ is compact for every $\varepsilon\geq 0$, regardless of whether $C^1$ is bounded or not.
	\end{remark}
	
	We conclude this subsection with a simple example illustrating how compactness of the approximate solution sets is lost at the threshold $\varepsilon^*$.
	
	\begin{example}\label{ex_compactness_threshold}
		Let $n=1$, $m=k=2$, $A=\{0,2\}$ and $F=[-1,1]$. Consider the constraint sets $C^1=\mathbb R$ and $C^2=\{2\}$. For every $x=(x^1,2)\in C$, we have
		\[
		\begin{aligned}
			f(x)&=\max\{\min\{|x^1|,2\},\ \min\{|x^1-2|,0\}\}\\
			&=\min\{|x^1|,2\}.
		\end{aligned}
		\]
		It follows that $\alpha=0$ and $S=\{(0,2)\}$. Moreover, for every $\varepsilon\geq 0$, we have
		\begin{equation}\label{ex_compactness_threshold_set}
			S_\varepsilon=
			\begin{cases}
				[-\varepsilon,\varepsilon]\times\{2\} & \text{if }0\leq\varepsilon<2,\\
				\mathbb R\times\{2\} & \text{if }\varepsilon\geq 2.
			\end{cases}
		\end{equation}
		Thus $S_\varepsilon$ is compact if and only if $\varepsilon<2$. On the other hand, since $J_u=\{1\}$ and
		\[
		\alpha_{-1}=\max\{|2-0|,\;|2-2|\}=2,
		\]
		we obtain $\varepsilon^*=\alpha_{-1}-\alpha=2$. In particular, $S_\varepsilon$ loses its compactness precisely at $\varepsilon=\varepsilon^*$, as characterized in Corollary~\ref{cor_compactness_threshold}.
	\end{example}
	
	\subsection{Uniqueness of solutions}
	
	Having characterized the compactness of the $\varepsilon$-solution sets, we now turn to the uniqueness of the exact solution of problem \eqref{problem_general_constraint}. Let
	\begin{equation}\label{p*}
		\mathcal P^*=\{P\in\mathcal P\mid\alpha_P=\alpha\}.
	\end{equation}
	Since $\mathcal P$ is finite and $\alpha=\min_{P\in\mathcal P}\alpha_P$, the set $\mathcal P^*$ is nonempty.
	
	\begin{proposition}\label{prop_uniqueness_characterization}
		Problem \eqref{problem_general_constraint} has a unique solution if and only if for every $j\in J$, the set
		\[
		\bigcup_{P\in\mathcal P^*}D_{P,j}(\alpha)
		\]
		is a singleton, where the sets $D_{P,j}(\alpha)$ are defined by~\eqref{f8_level}.
	\end{proposition}
	\begin{proof}
		By \eqref{exact_solution_representation}, we have
		\[
		S=\bigcup_{P\in\mathcal P^*}
		\left(D_{P,1}(\alpha)\times\cdots\times D_{P,k}(\alpha)\right).
		\]
		For every $P\in\mathcal P^*$, the sets $D_{P,j}(\alpha)$, $j\in J$, are nonempty.
		
		Suppose first that problem \eqref{problem_general_constraint} has a unique solution $\bar x=(\bar x^1,\ldots,\bar x^k)$. For every $P\in\mathcal P^*$, we have
		\[
		D_{P,1}(\alpha)\times\cdots\times D_{P,k}(\alpha)=\{\bar x\}.
		\]
		Since all the factors in the above product are nonempty, it follows that
		\[
		D_{P,j}(\alpha)=\{\bar x^j\}
		\quad\text{for every }j\in J.
		\]
		Consequently,
		\[
		\bigcup_{P\in\mathcal P^*}D_{P,j}(\alpha)=\{\bar x^j\}
		\quad\text{for every }j\in J.
		\]
		
		Conversely, suppose that for every $j\in J$, there exists $\bar x^j\in C^j$ such that
		\[
		\bigcup_{P\in\mathcal P^*}D_{P,j}(\alpha)=\{\bar x^j\}.
		\]
		By the nonemptiness of $D_{P,j}(\alpha)$, we obtain
		\[
		D_{P,j}(\alpha)=\{\bar x^j\}
		\quad\text{for every }P\in\mathcal P^*\text{ and }j\in J.
		\]
		Therefore, by \eqref{exact_solution_representation}, we have
		\[
		S=\{(\bar x^1,\ldots,\bar x^k)\},
		\]
		which completes the proof.
	\end{proof}
	
	We next establish a necessary condition for uniqueness in terms of the optimal values of the reduced problems introduced in \eqref{reduced_problem_value}.
	
	\begin{proposition}\label{prop_uniqueness_reduced_problem}
		Suppose that $k\geq 2$. If problem \eqref{problem_general_constraint} has a unique solution, then
		\begin{equation}\label{uniqueness_reduced_condition}
			\alpha<\alpha_{-j}
		\end{equation}
		for every $j\in J$ such that $C^j$ contains at least two distinct points.
	\end{proposition}
	\begin{proof}
		Suppose that problem \eqref{problem_general_constraint} has a unique solution. Fix any $j\in J$ such that $C^j$ contains at least two distinct points.
		
		Assume to the contrary that $\alpha=\alpha_{-j}$. By \eqref{reduced_partition_value}, there exists $P=(I_1,\ldots,I_k)\in\mathcal P$ such that
		\[
		I_j=\emptyset\quad\text{and}\quad\alpha_P=\alpha.
		\]
		Thus $P\in\mathcal P^*$. Since $I_j=\emptyset$, it follows from~\eqref{f8} that $\varphi_{P,j}\equiv 0$. This together with \eqref{f8_level} and $\alpha\geq 0$ gives
		\[
		D_{P,j}(\alpha)=C^j.
		\]
		Consequently,
		\[
		C^j\subset\bigcup_{P\in\mathcal P^*}D_{P,j}(\alpha).
		\]
		Since $C^j$ contains at least two distinct points, Proposition~\ref{prop_uniqueness_characterization} implies that problem \eqref{problem_general_constraint} does not have a unique solution, a contradiction. Hence \eqref{uniqueness_reduced_condition} holds.
	\end{proof}
	
	The final example of this subsection shows that the converse of Proposition~\ref{prop_uniqueness_reduced_problem} does not hold, even when $F$ and the component constraint sets are compact and convex.
	
	\begin{example}\label{ex_uniqueness_reduced_condition}
		Let $n=1$, $m=3$, $k=2$, $A=\{0,2,5\}$ and $F=[-1,1]$. Consider the constraint sets $C^1=[0,2]$ and $C^2=[4,6]$. For every $x=(x^1,x^2)\in C$, we have
		\[
		f(x)=\max\{|x^1|,\;|x^1-2|,\;|x^2-5|\}.
		\]
		Since
		\[
		\max\{|x^1|,\;|x^1-2|\}\geq 1
		\]
		for every $x^1\in C^1$, with equality if and only if $x^1=1$, we obtain
		\[
		\alpha=1
		\quad\text{and}\quad
		S=\{1\}\times[4,6].
		\]
		On the other hand, we have
		\[
		\begin{aligned}
			\alpha_{-1}
			&=\min_{z\in[4,6]}\max\{|z|,\;|z-2|,\;|z-5|\}=4,\\
			\alpha_{-2}
			&=\min_{z\in[0,2]}\max\{|z|,\;|z-2|,\;|z-5|\}=3.
		\end{aligned}
		\]
		Thus $\alpha<\alpha_{-j}$ for every $j\in J$, but problem \eqref{problem_general_constraint} does not have a unique solution.
	\end{example}

	\section{Metric well-setness, Tykhonov well-posedness and error bounds}\label{sect3}
	
	In this section, we investigate the behavior of the $\varepsilon$-solution sets as $\varepsilon\downarrow 0$ and establish both qualitative and quantitative stability properties of problem \eqref{problem_general_constraint}. 
	
	For any nonempty subset $\Omega$ of a Euclidean space, we denote by $d(x,\Omega)$ the Euclidean distance from $x$ to $\Omega$, that is,
	\[
	d(x,\Omega)=\inf_{y\in\Omega}\|x-y\|.
	\]

	Recall that a sequence $\{x_r\}$ in $C$ is called a \textit{minimizing sequence} of problem \eqref{problem_general_constraint} if $$f(x_r)\to\alpha=\inf_{x\in C}f(x).$$
	
	\begin{definition}\label{def_wellposedness}
		Problem \eqref{problem_general_constraint} is said to be
		\begin{enumerate}[{\rm (i)}]
			\item \emph{metrically well-set} (see \cite{penot}) if its exact solution set $S$ is nonempty and
			\[
			\lim_{r\to\infty}d(x_r,S)=0
			\]
			for every minimizing sequence $\{x_r\}$.
			
			\item \emph{Tykhonov well-posed} (see \cite{Tikhonov1966}) if it has a unique solution $\bar x$ and every minimizing sequence converges to $\bar x$.
		\end{enumerate}
	\end{definition}
	
	The following theorem establishes a property of the $\varepsilon$-solution sets that plays a fundamental role in our subsequent stability analysis.
	
	\begin{theorem}\label{thm_generalized_tykhonov}
		The approximate solution sets of problem \eqref{problem_general_constraint} satisfy
		\begin{equation}\label{wellset_epsilon_solution}
			\lim_{\varepsilon\downarrow 0}\sup_{x\in S_\varepsilon}d(x,S)=0.
		\end{equation}
	\end{theorem}
	
	\begin{proof}
		Suppose to the contrary that \eqref{wellset_epsilon_solution} does not hold. Then there exist $\delta>0$, a sequence $\{\varepsilon_r\}$ of positive numbers converging to zero and a sequence $\{x_r\}$ with $x_r\in S_{\varepsilon_r}$ such that
		\begin{equation}\label{wellset_contradiction}
			d(x_r,S)\geq\delta
			\quad\text{for every }r.
		\end{equation}
		By \eqref{f17} and the finiteness of $\mathcal P$, passing to a subsequence if necessary, we may assume that there exists $P=(I_1,\ldots,I_k)\in\mathcal P$ such that
		\[
		\alpha_P\leq\alpha+\varepsilon_r
		\quad\text{and}\quad
		x_r^j\in D_{P,j}(\alpha+\varepsilon_r)
		\]
		for every $j\in J$ and every $r$. Since $\alpha\leq\alpha_P$ by \eqref{key5} and
		$\varepsilon_r\to 0$, we have $\alpha_P=\alpha$.
		Then it follows from \eqref{p*} that $P\in\mathcal P^*$. 
		Let
		\[
		J_+=\{j\in J\mid I_j\ne\emptyset\}.
		\]
		For each $j\in J_+$, choose any $i\in I_j$. By \eqref{f8}, \eqref{f8_level} and Lemma~\ref{lemmarho0}(vii), we have
		\[
		\|x_r^j-a^i\|\leq\|F\|\rho_F(x_r^j-a^i)
		\leq\|F\|(\alpha+\varepsilon_r).
		\]
		Thus the sequence $\{x_r^j\}$ is bounded for every $j\in J_+$. Since $J_+$ is finite and the sets $C^j$, $j\in J$, are closed, passing to a further subsequence if necessary, we may assume that
		\[
		x_r^j\to\bar x^j\in C^j
		\quad\text{for every }j\in J_+.
		\]
		By the continuity of $\varphi_{P,j}$ and the fact that
		\[
		\varphi_{P,j}(x_r^j)\leq\alpha+\varepsilon_r,
		\]
		we obtain $\varphi_{P,j}(\bar x^j)\leq\alpha$ for every $j\in J_+$. Consequently,
		\[
		\bar x^j\in D_{P,j}(\alpha)
		\quad\text{for every }j\in J_+.
		\]
		
		For every $r$, define $y_r=(y_r^1,\ldots,y_r^k)$ by
		\[
		y_r^j=
		\begin{cases}
			\bar x^j & \text{if }j\in J_+,\\
			x_r^j & \text{if }j\in J\setminus J_+.
		\end{cases}
		\]
		Since $D_{P,j}(\alpha)=C^j$ for every $j\in J\setminus J_+$, we have
		\[
		y_r\in D_{P,1}(\alpha)\times\cdots\times D_{P,k}(\alpha).
		\]
		This together with $P\in\mathcal P^*$ and \eqref{exact_solution_representation} implies that $y_r\in S$. Therefore,
		\[
		d(x_r,S)\leq\|x_r-y_r\|
		=\left(\sum_{j\in J_+}\|x_r^j-\bar x^j\|^2\right)^{1/2}
		\to 0,
		\]
		which contradicts \eqref{wellset_contradiction}. The proof is complete.
	\end{proof}
	
	As an immediate consequence of Theorem~\ref{thm_generalized_tykhonov}, we obtain the following result.
	
	\begin{corollary}\label{prop_tykhonov_wellposed}
		The following assertions hold:
		\begin{enumerate}[{\rm (i)}]
			\item Problem \eqref{problem_general_constraint} is metrically well-set.
			
			\item Problem \eqref{problem_general_constraint} is Tykhonov well-posed if and only if it has a unique solution.
		\end{enumerate}
	\end{corollary}
	
	\begin{proof}
		Let $\{x_r\}$ be any minimizing sequence of problem \eqref{problem_general_constraint}. Put $\varepsilon_r=f(x_r)-\alpha+1/r$. Then $\varepsilon_r>0$, $\varepsilon_r\to 0$ and $x_r\in S_{\varepsilon_r}$. By Theorem~\ref{thm_generalized_tykhonov}, we have
		\[
		d(x_r,S)\leq\sup_{x\in S_{\varepsilon_r}}d(x,S)\to 0.
		\]
		This proves (i).
		
		If problem \eqref{problem_general_constraint} has a unique solution $\bar x$, then $S=\{\bar x\}$. By (i), we obtain
		\[
		\|x_r-\bar x\|=d(x_r,S)\to 0.
		\]
		Thus problem \eqref{problem_general_constraint} is Tykhonov well-posed. The converse follows directly from Definition~\ref{def_wellposedness}(ii).
	\end{proof}

	While metric well-setness guarantees that approximate solutions approach the exact solution set as the approximation error tends to zero, error bounds provide quantitative estimates of this behavior (see, e.g., \cite[Section~6.1]{Ioffe2017}). We next investigate conditions under which such estimates can be established for problem~\eqref{problem_general_constraint}.
	
	\begin{definition}\label{def_error_bound}
		Problem \eqref{problem_general_constraint} is said to admit a \emph{H\"older error bound near the optimal value} if there exist $\kappa>0$, $\varepsilon_0>0$ and $\theta\in(0,1]$ such that
		\begin{equation}\label{holder_error_bound}
			d(x,S)\leq\kappa(f(x)-\alpha)^\theta
			\quad\text{for every }x\in S_{\varepsilon_0}.
		\end{equation}
		If \eqref{holder_error_bound} holds with $\theta=1$, then the problem is said to admit a \emph{linear error bound near the optimal value}.
	\end{definition}

	\begin{remark}\label{rem_error_bound_growth}
		The H\"older error bound \eqref{holder_error_bound} is equivalent to the growth condition of order $p$ (see, e.g., \cite[Section~3, formula~(7)]{KlatteKummer2022})
		\[
		f(x)\geq\alpha+c\,d(x,S)^p
		\quad\text{for every }x\in S_{\varepsilon_0},
		\]
		where $p=1/\theta$ and $c=\kappa^{-1/\theta}$. In particular, the linear error bound corresponds to the weak sharp minimum property on $S_{\varepsilon_0}$ (see \cite[p.~1340]{BurkeFerris1993}), while the H\"older error bound with exponent $1/2$ corresponds to the quadratic growth condition on $S_{\varepsilon_0}$.
		
		Clearly, the existence of a linear error bound implies the existence of a H\"older error bound, which in turn implies metric well-setness. Moreover, by Corollary~\ref{prop_tykhonov_wellposed}, metric well-setness together with uniqueness of the solution yields Tykhonov well-posedness for problem \eqref{problem_general_constraint}. As will be shown at the end of this section, neither metric
		well-setness nor Tykhonov well-posedness necessarily implies
		the existence of a H\"older error bound. Moreover, the
		existence of a H\"older error bound does not necessarily
		imply the existence of a linear error bound.
	\end{remark}
	
	We next establish sufficient conditions for error bounds for problem \eqref{problem_general_constraint}. 
	
	\begin{proposition}\label{thm_error_bound_reduction}
		Suppose that there exist $\delta>0$, $\kappa>0$ and $\theta\in(0,1]$ such that
		\begin{equation}\label{component_error_bound}
			d(u,D_{P,j}(\alpha))
			\leq\kappa[\varphi_{P,j}(u)-\alpha]_+^\theta
		\end{equation}
		for every $P=(I_1,\ldots,I_k)\in\mathcal P^*$, every $j\in J$ with $I_j\ne\emptyset$ and every $u\in D_{P,j}(\alpha+\delta)$, where $[t]_+=\max\{t,0\}$. Then there exists $\varepsilon_0>0$ such that
		\begin{equation}\label{global_holder_error_bound}
			d(x,S)\leq\sqrt{k}\kappa(f(x)-\alpha)^\theta
		\end{equation}
		for every $x\in S_{\varepsilon_0}$.
	\end{proposition}
	
	\begin{proof}
		By \eqref{key5}, \eqref{p*} and the finiteness of $\mathcal P$, we have
		\[
		\inf_{P\in\mathcal P\setminus\mathcal P^*}(\alpha_P-\alpha)>0,
		\]
		where we use the convention $\inf\emptyset=+\infty$. Choose $\varepsilon_0\in(0,\delta]$ such that
		\[
		\varepsilon_0<
		\inf_{P\in\mathcal P\setminus\mathcal P^*}(\alpha_P-\alpha).
		\]
		By \eqref{p*} and the choice of $\varepsilon_0$, we have
		\[
		\{P\in\mathcal P\mid\alpha_P\leq\alpha+\varepsilon_0\}
		=\mathcal P^*.
		\]
		Fix any $x\in S_{\varepsilon_0}$ and put $\varepsilon=f(x)-\alpha$. By \eqref{f17}, there exists $P=(I_1,\ldots,I_k)\in\mathcal P$ with $\alpha_P\leq\alpha+\varepsilon$ such that
		\[
		x^j\in D_{P,j}(\alpha+\varepsilon)
		\quad\text{for every }j\in J.
		\]
		Since $0\leq\varepsilon\leq\varepsilon_0$, we have $\alpha_P\leq\alpha+\varepsilon_0$ and hence $P\in\mathcal P^*$. Let
		\[
		J_+=\{j\in J\mid I_j\ne\emptyset\}.
		\]
		Since $\varepsilon\leq\varepsilon_0\leq\delta$, we have $x^j\in D_{P,j}(\alpha+\delta)$ for every $j\in J_+$. Thus, by \eqref{component_error_bound}, we obtain
		\[
		d(x^j,D_{P,j}(\alpha))
		\leq\kappa[\varphi_{P,j}(x^j)-\alpha]_+^\theta
		\leq\kappa\varepsilon^\theta
		\]
		for every $j\in J_+$.
		On the other hand, since $D_{P,j}(\alpha)=C^j$ for every $j\in J\setminus J_+$, we have
		\[
		d(x^j,D_{P,j}(\alpha))=0
		\quad\text{for every }j\in J\setminus J_+.
		\]
		By \eqref{exact_solution_representation}, we obtain
		\begin{align*}
			d(x,S)
			&\leq d(x,D_{P,1}(\alpha)\times\cdots\times D_{P,k}(\alpha))\\
			&=\left(\sum_{j\in J_+}d(x^j,D_{P,j}(\alpha))^2\right)^{1/2}\\
			&\leq\sqrt{k}\kappa\varepsilon^\theta\\
			&=\sqrt{k}\kappa(f(x)-\alpha)^\theta,
		\end{align*}
		which completes the proof.
	\end{proof}
	
	Recall that a subset of $\mathbb{R}^n$ is said to be polyhedral if it can be represented as the intersection of finitely many closed half-spaces. A subset of $\mathbb{R}^n$ is said to be semialgebraic if it can be represented as a finite union of sets of the form
	\[
	\{x\in\mathbb{R}^n\mid p_i(x)=0,\ i=1,\ldots,r,\ 
	q_j(x)>0,\ j=1,\ldots,s\},
	\]
	where $p_i$ and $q_j$ are real polynomials (see \cite[Definition 1.2]{HaPham2017}). Clearly, every polyhedral set is semialgebraic.

	As applications of Proposition~\ref{thm_error_bound_reduction}, we establish linear and H\"older error bounds under polyhedrality and semialgebraicity assumptions, respectively.
	
	\begin{theorem}\label{thm_polyhedral_semialgebraic_error_bound}
		The following assertions hold:
		\begin{enumerate}[{\rm (i)}]
			\item If $F$ and the sets $C^j$, $j\in J$, are polyhedral, then problem \eqref{problem_general_constraint} admits a linear error bound near the optimal value.
			
			\item If $F$ and the sets $C^j$, $j\in J$, are semialgebraic, then problem \eqref{problem_general_constraint} admits a H\"older error bound near the optimal value.
		\end{enumerate}
	\end{theorem}
	
	\begin{proof}
		First, we show that $D_{P,j}(\alpha)\ne\emptyset$ for every $P\in\mathcal P^*$ and every $j\in J$. Fix any $P\in\mathcal P^*$. By \eqref{p*} and \eqref{f19}, there exists $\bar x=(\bar x^1,\ldots,\bar x^k)\in C$ such that
		\[
		f_P(\bar x)=\alpha_P=\alpha.
		\]
		By \eqref{f9}, we have
		\[
		\max_{j\in J}\varphi_{P,j}(\bar x^j)=\alpha,
		\]
		which implies that $\varphi_{P,j}(\bar x^j)\leq\alpha$ for every $j\in J$. Since $\bar x^j\in C^j$ for every $j\in J$, it follows from \eqref{f8_level} that
		\[
		\bar x^j\in D_{P,j}(\alpha)
		\quad\text{for every }j\in J.
		\]
		Hence $D_{P,j}(\alpha)\ne\emptyset$ for every $j\in J$.
		Since $P\in\mathcal P^*$ was arbitrary, the claim follows.

		(i) Since $F$ is polyhedral and $0\in\operatorname{int}F$, there exist $v_1,\ldots,v_q\in\mathbb R^n$ such that
		\[
		F=\{u\in\mathbb R^n\mid \langle v_l,u\rangle\leq 1,\ l=1,\ldots,q\}.
		\]
		Therefore, for every $u\in\mathbb R^n$ and every $t>0$, we have
		\begin{equation}\label{key1}
			u\in tF
			\iff \frac{u}{t}\in F
			\iff \max_{1\leq l\leq q}\langle v_l,u\rangle\leq t.
		\end{equation}
		By the boundedness of $F$, we have
		\begin{equation}\label{key911}
			\max_{1\leq l\leq q}\langle v_l,u\rangle>0
			\quad\text{for every }u\ne 0.
		\end{equation}
		Indeed, otherwise there would exist $u\ne 0$ such that $\langle v_l,u\rangle\leq 0$ for every $l=1,\ldots,q$. This would imply that $tu\in F$ for every $t\geq 0$, contradicting the boundedness of $F$. Combining \eqref{key1}, \eqref{key911} and~\eqref{gauge}, we obtain
		\[
		\rho_F(u)
		=\inf\left\{t>0\mid\max_{1\leq l\leq q}\langle v_l,u\rangle\leq t\right\}
		=\max_{1\leq l\leq q}\langle v_l,u\rangle
		\quad\text{for every }u\ne 0.
		\]
		Since $\rho_F(0)=0$, we conclude that
		\[
		\rho_F(u)=\max_{1\leq l\leq q}\langle v_l,u\rangle
		\quad\text{for every }u\in\mathbb R^n.
		\]
		Fix any $P=(I_1,\ldots,I_k)\in\mathcal P^*$ and any $j\in J$ with $I_j\ne\emptyset$. By \eqref{f8} and \eqref{f8_level}, we have
		\[
		D_{P,j}(\alpha)=\{u\in C^j\mid \langle v_l,u-a^i\rangle\leq\alpha,\ i\in I_j,\ l=1,\ldots,q\}.
		\]
		Since $C^j$ is polyhedral, it can be represented as
		\[
		C^j=\{u\in\mathbb R^n\mid B^ju\leq b^j\}
		\]
		for some matrix $B^j$ and vector $b^j$. Thus
		\[
		D_{P,j}(\alpha)
		=\{u\in\mathbb R^n\mid B^ju\leq b^j,\ 
		\langle v_l,u-a^i\rangle\leq\alpha,\ 
		i\in I_j,\ l=1,\ldots,q\}.
		\]
		Since $D_{P,j}(\alpha)$ is nonempty, Hoffman's error bound theorem (see \cite[p.~263]{Hoffman1952}) implies that there exists $\kappa_{P,j}>0$ such that
		\begin{align*}
			d(u,D_{P,j}(\alpha))
			\leq\kappa_{P,j}\max\left\{
			\|[B^ju-b^j]_+\|_\infty,
			\max_{\substack{i\in I_j\\1\leq l\leq q}}
			[\langle v_l,u-a^i\rangle-\alpha]_+
			\right\}
		\end{align*}
		for every $u\in\mathbb R^n$, where the positive part
		of a vector is taken componentwise and $\|\cdot\|_\infty$
		denotes the maximum norm. In particular, for every $u\in C^j$, we have $[B^ju-b^j]_+=0$ and hence
		\begin{align*}
			d(u,D_{P,j}(\alpha))
			&\leq\kappa_{P,j}\max_{\substack{i\in I_j\\1\leq l\leq q}}
			[\langle v_l,u-a^i\rangle-\alpha]_+\\
			&=\kappa_{P,j}[\varphi_{P,j}(u)-\alpha]_+.
		\end{align*}
		By the finiteness of $\mathcal P^*$ and $J$, there exists $\kappa>0$ such that
		\[
		d(u,D_{P,j}(\alpha))
		\leq\kappa[\varphi_{P,j}(u)-\alpha]_+
		\]
		for every $P=(I_1,\ldots,I_k)\in\mathcal P^*$, every $j\in J$ with $I_j\ne\emptyset$ and every $u\in C^j$. Since $D_{P,j}(\alpha+\delta)\subset C^j$ for every $\delta>0$, assertion (i) follows from Proposition~\ref{thm_error_bound_reduction} with $\theta=1$.
		
		(ii) Since $F$ is semialgebraic, the set $F\times[0,+\infty)$ is semialgebraic (see \cite[Proposition~1.6(i)]{HaPham2017}). 
		By~\eqref{gauge} and the fact that $F$ is compact and
		convex with $0\in\operatorname{int}F$, we have
		\[
		\operatorname{epi}\rho_F
		=\{(tv,t)\mid v\in F,\ t\geq 0\}.
		\]
		Thus $\operatorname{epi}\rho_F$ is the image of $F\times[0,+\infty)$ under the polynomial map $(v,t)\mapsto(tv,t)$. By the Tarski--Seidenberg theorem (see \cite[Theorem~1.5]{HaPham2017}), the set $\operatorname{epi}\rho_F$ is semialgebraic. Since $\rho_F$ is continuous on $\mathbb R^n$ by Lemma~\ref{lemmarho0}(iv), its graph is the boundary of its epigraph, that is,
		\[
		\operatorname{gph}\rho_F=\operatorname{bd}(\operatorname{epi}\rho_F).
		\]
		It follows from \cite[Proposition~1.6(ii)]{HaPham2017} that $\operatorname{gph}\rho_F$ is semialgebraic. Therefore, $\rho_F$ is semialgebraic.
		Consequently, by \eqref{f8}, \eqref{f8_level} and the semialgebraicity of the sets $C^j$, $j\in J$, the function $\varphi_{P,j}$ and the sets $D_{P,j}(\alpha)$ and $D_{P,j}(\alpha+1)$ are semialgebraic for every $P=(I_1,\ldots,I_k)\in\mathcal P^*$ and every $j\in J$ with $I_j\ne\emptyset$.
		
		Fix any $P=(I_1,\ldots,I_k)\in\mathcal P^*$ and any $j\in J$ with $I_j\ne\emptyset$. By the closedness of $C^j$ and the continuity of $\varphi_{P,j}$, the set $D_{P,j}(\alpha+1)$ is closed. Moreover, choosing any $i\in I_j$, it follows from \eqref{f8}, \eqref{f8_level} and Lemma~\ref{lemmarho0}(vii) that
		\[
		\|u-a^i\|\leq\|F\|\rho_F(u-a^i)
		\leq\|F\|(\alpha+1)
		\]
		for every $u\in D_{P,j}(\alpha+1)$. Thus $D_{P,j}(\alpha+1)$ is bounded and hence compact. Consider the continuous semialgebraic function $h:D_{P,j}(\alpha+1)\to\mathbb R$ defined by
		\[
		h(u)=[\varphi_{P,j}(u)-\alpha]_+.
		\]
		By \eqref{f8_level}, we have
		\[
		h^{-1}(0)=D_{P,j}(\alpha).
		\]
		Since $D_{P,j}(\alpha)$ is nonempty, the classical {\L}ojasiewicz inequality (see \cite[Corollary~1.2]{HaPham2017}) implies that there exist $c_{P,j}>0$ and $p_{P,j}>0$ such that
		\[
		h(u)\geq c_{P,j}d(u,D_{P,j}(\alpha))^{p_{P,j}}\quad\text{for every }u\in D_{P,j}(\alpha+1).
		\]
		Setting $\theta_{P,j}=1/p_{P,j}$ and $\kappa_{P,j}=c_{P,j}^{-1/p_{P,j}}$, we obtain
		\[
		d(u,D_{P,j}(\alpha))
		\leq\kappa_{P,j}[\varphi_{P,j}(u)-\alpha]_+^{\theta_{P,j}}\quad\text{for every }u\in D_{P,j}(\alpha+1).
		\]
		By the finiteness of $\mathcal P^*$ and $J$, we can choose $\kappa>0$ and $\theta\in(0,1]$ such that $\kappa\geq\kappa_{P,j}$ and $\theta\leq\theta_{P,j}$ for every $P=(I_1,\ldots,I_k)\in\mathcal P^*$ and every $j\in J$ with $I_j\ne\emptyset$. Since
		\[
		0\leq[\varphi_{P,j}(u)-\alpha]_+\leq 1
		\quad\text{for every }u\in D_{P,j}(\alpha+1),
		\]
		we obtain
		\[
		d(u,D_{P,j}(\alpha))
		\leq\kappa[\varphi_{P,j}(u)-\alpha]_+^\theta
		\]
		for every $P=(I_1,\ldots,I_k)\in\mathcal P^*$, every $j\in J$ with $I_j\ne\emptyset$ and every $u\in D_{P,j}(\alpha+1)$. Assertion (ii) now follows from Proposition~\ref{thm_error_bound_reduction} with $\delta=1$.
	\end{proof}
	
	\begin{remark}
		The error bounds established in Theorem~\ref{thm_polyhedral_semialgebraic_error_bound} yield
		\[
		\sup_{x\in S_\varepsilon}d(x,S)\leq\kappa\varepsilon^\theta
		\quad\text{for every }\varepsilon\in[0,\varepsilon_0],
		\]
		for some $\kappa>0$, $\varepsilon_0>0$ and $\theta\in(0,1]$, even when the approximate solution sets $S_\varepsilon$ are unbounded. In the polyhedral case, one can take $\theta=1$.
	\end{remark}

	The following example shows that the converse implications discussed in Remark~\ref{rem_error_bound_growth} do not hold in general, even when $F$ and the component constraint sets are compact and convex.
	
	\begin{example}\label{ex_error_bound_relationships}
		Consider problem \eqref{problem_general_constraint} with $n=2$, $m=k=1$, $a^1=(0,0)$, $F=[-1,1]^2$ and
		\[
		C^1=\left\{(t,s)\in\mathbb R^2\mid |t|\leq\frac12,\ 1+h(t)\leq s\leq 2\right\},
		\]
		where $h$ is a continuous convex function on $[-1/2,1/2]$ satisfying $h(0)=0$ and $0<h(t)\leq 1$ for every $t\in[-1/2,1/2]\setminus\{0\}$. Clearly, $C^1$ is nonempty, compact and convex.
		For every $(t,s)\in C^1$, since $|t|\leq 1/2$ and
		$s\geq 1$, we have
		\[
		f(t,s)=\rho_F(t,s)=\max\{|t|,|s|\}=s.
		\] 
		Consequently, $\alpha=1$ and $S=\{\bar x\}$, where $\bar x=(0,1)$. By Corollary~\ref{prop_tykhonov_wellposed}, the problem is Tykhonov well-posed.
		
		\medskip
		\noindent{\rm (i)} Let $h(t)=t^2$. For every $x=(t,s)\in C^1$, since $t^2\leq s-1$ and $0\leq s-1\leq 1$, we have
		\begin{align*}
			d(x,S)^2
			&=t^2+(s-1)^2\\
			&\leq 2(s-1)\\
			&=2(f(x)-\alpha).
		\end{align*}
		Hence the problem admits a H\"older error bound near
		the optimal value with exponent $1/2$.
		
		On the other hand, for every $t\in[-1/2,1/2]\setminus\{0\}$, put $x_t=(t,1+t^2)$. Then $x_t\in C^1$, $f(x_t)-\alpha=t^2$ and $d(x_t,S)\geq |t|$. Thus, for every $\theta>1/2$, we have
		\[
		\frac{d(x_t,S)}{(f(x_t)-\alpha)^\theta}
		\geq |t|^{1-2\theta}\to+\infty
		\quad\text{as }t\to 0.
		\]
		Since $f(x_t)\to\alpha$ as $t\to 0$, it follows that $1/2$ is the largest exponent for which the problem admits a H\"older error bound near the optimal value. In particular, the problem does not admit a linear error bound near the optimal value.
		
		\medskip
		\noindent{\rm (ii)} Let
		\[
		h(t)=
		\begin{cases}
			e^{-1/t^2} & \text{if }t\ne 0,\\
			0 & \text{if }t=0.
		\end{cases}
		\]
		Since $h$ is twice continuously differentiable with $h''(0)=0$ and
		\[
		h''(t)=\frac{2(2-3t^2)}{t^6}e^{-1/t^2}>0\quad\text{for every }t\in[-1/2,1/2]\setminus\{0\},
		\]
		it is convex on $[-1/2,1/2]$. For every $t\in[-1/2,1/2]\setminus\{0\}$, put $x_t=(t,1+h(t))$. Then $x_t\in C^1$ and
		\[
		f(x_t)-\alpha=h(t)=e^{-1/t^2}.
		\]
		Since $d(x_t,S)\geq |t|$, for every $\theta>0$, we have
		\[
		\frac{d(x_t,S)}{(f(x_t)-\alpha)^\theta}
		\geq |t|e^{\theta/t^2}\to+\infty
		\quad\text{as }t\to 0.
		\]
		Since $f(x_t)\to\alpha$ as $t\to 0$, the problem does not admit a H\"older error bound near the optimal value for any exponent $\theta\in(0,1]$, despite being Tykhonov well-posed.
	\end{example}
	
	\section{Toland--Singer duality and approximate solution sets}
	\label{sect4}
	
	In this section, we investigate the difference-of-convex (DC) structure of problem \eqref{problem_general_constraint} and its Toland--Singer dual formulation. Particular attention is paid to the relationships between the exact and approximate solution sets of the primal and dual problems and to the transfer of primal error bounds through primal recovery.

	Throughout this section and the next one, we assume further that $C^j$ is convex for every $j\in J$. Thus $C$ is a nonempty closed convex subset of $\mathbb R^{nk}$.
	
	For each $i\in I$, define the functions $g_i,h_i:\mathbb R^{nk}\to\mathbb R$ by
	\begin{equation}\label{gi_dc}
		g_i(x)=\sum_{j\in J}\rho_F(x^j-a^i)
	\end{equation}
	and
	\begin{equation}\label{hi_dc}
		h_i(x)=\max_{s\in J}\sum_{j\in J\setminus\{s\}}\rho_F(x^j-a^i),
	\end{equation}
	where an empty sum is understood to be zero. It follows from Lemma~\ref{lemmarho0}(i), (ii) and (iv) that $g_i$ and $h_i$ are continuous and convex on $\mathbb R^{nk}$ for every $i\in I$.
	
	By the standard calculus rules for DC functions (see \cite[Proposition 4.1]{Hoangtuy}) and the arguments in \cite[Section 3]{LNSYkcenter}, we obtain the following DC representation of the objective function $f$ in~\eqref{problem_general_constraint}.
	
	\begin{proposition}\label{prop_dc_decomposition}
		Let $g,h:\mathbb R^{nk}\to\mathbb R$ be defined by
		\begin{equation}\label{keyg}
			g(x)=\max_{i\in I}\left\{g_i(x)+\sum_{p\in I\setminus\{i\}}h_p(x)\right\}
		\end{equation}
		and
		\begin{equation}\label{keyh}
			h(x)=\sum_{i\in I}h_i(x),
		\end{equation}
		respectively. Then $g$ and $h$ are continuous and convex on $\mathbb R^{nk}$ and the objective function $f$ in~\eqref{problem_general_constraint} admits the following DC representation:
		\begin{equation}\label{dc_representation}
			f(x)=g(x)-h(x)
			\quad\text{for every }x\in\mathbb R^{nk}.
		\end{equation}
	\end{proposition}
	
	\begin{proof}
		The continuity and convexity of $g$ and $h$ follow from those of $g_i$ and $h_i$, $i\in I$. By \eqref{gi_dc} and \eqref{hi_dc}, for every $i\in I$ and every $x\in\mathbb R^{nk}$, we have
		\begin{align*}
			g_i(x)-h_i(x)
			&=\sum_{j\in J}\rho_F(x^j-a^i)
			-\max_{s\in J}\sum_{j\in J\setminus\{s\}}\rho_F(x^j-a^i)\\
			&=\min_{s\in J}\rho_F(x^s-a^i).
		\end{align*}
		Combining this with \eqref{keyg} and \eqref{keyh}, we obtain
		\begin{align*}
			f(x)
			&=\max_{i\in I}\{g_i(x)-h_i(x)\}\\
			&=\max_{i\in I}\left\{g_i(x)+\sum_{p\in I\setminus\{i\}}h_p(x)\right\}
			-\sum_{i\in I}h_i(x)\\
			&=g(x)-h(x).
		\end{align*}
	\end{proof}
	
	Let $\delta_C$ denote the indicator function of $C$, that is,
	\[
	\delta_C(x)=
	\begin{cases}
		0 & \text{if }x\in C,\\
		+\infty & \text{otherwise}.
	\end{cases}
	\]
	Put
	\begin{equation}\label{gC_definition}
		g_C=g+\delta_C.
	\end{equation}
	Clearly, $g_C$ is proper, lower semicontinuous and convex. By Proposition~\ref{prop_dc_decomposition}, problem \eqref{problem_general_constraint} can be rewritten as the DC programming problem
	\begin{equation}\label{dc_primal_problem}
		\min_{x\in\mathbb R^{nk}}\{g_C(x)-h(x)\}.
	\end{equation}
	
	For subsequent use, we recall some basic notions from convex analysis (see, e.g., \cite{r,Hoangtuy}).
	\begin{definition}
		Let $\varphi:\mathbb R^{nk}\to\mathbb R\cup\{+\infty\}$ be a proper function.
		\begin{enumerate}[{\rm (i)}]
			\item The \emph{effective domain} of $\varphi$ is defined by
			\[
			\operatorname{dom}\varphi=\{x\in\mathbb R^{nk}\mid\varphi(x)<+\infty\}.
			\]
			
			\item The \emph{Fenchel conjugate} of $\varphi$ is the function $\varphi^*:\mathbb R^{nk}\to\mathbb R\cup\{+\infty\}$ defined by
			\[
			\varphi^*(v)=\sup_{x\in\mathbb R^{nk}}\{\langle v,x\rangle-\varphi(x)\}.
			\]
			
			\item If $\varphi$ is convex, its \emph{subdifferential} at $\bar x\in\operatorname{dom}\varphi$ is defined by
			\[
			\partial\varphi(\bar x)=\{v\in\mathbb R^{nk}\mid\varphi(x)\geq\varphi(\bar x)+\langle v,x-\bar x\rangle\ \text{for all }x\in\mathbb R^{nk}\}.
			\]
			If $\bar x\notin\operatorname{dom}\varphi$, we set $\partial\varphi(\bar x)=\emptyset$. 
		\end{enumerate}
	\end{definition}

	Associated with problem \eqref{dc_primal_problem}, we consider the Toland--Singer dual problem (see \cite{Toland1978,Toland1979,Singer1979,TaoBernoussi1988})
	\begin{equation}\label{TS_dual_problem}
		\inf_{v\in\operatorname{dom}h^*}\{h^*(v)-g_C^*(v)\}.
	\end{equation}
		Since $g_C(x)\geq h(x)+\alpha$ for every $x\in\mathbb R^{nk}$, we have
	\[
	g_C^*(v)\leq h^*(v)-\alpha
	\quad\text{for every }v\in\mathbb R^{nk}.
	\]
	In particular, $\operatorname{dom}h^*\subset\operatorname{dom}g_C^*$ and the objective function in \eqref{TS_dual_problem} is finite on $\operatorname{dom}h^*$.
	
	Let $S^*$ denote the exact solution set of problem \eqref{TS_dual_problem}. For every $\varepsilon\geq 0$, put
	\[
	S_\varepsilon^*
	=\{v\in\operatorname{dom}h^*\mid
	h^*(v)-g_C^*(v)\leq\alpha+\varepsilon\}.
	\]
	
	Based on the classical Toland--Singer duality principle (see, e.g., \cite{Toland1978,Toland1979,Singer1979}), we establish the following relationships between the exact and approximate solution sets of problems \eqref{dc_primal_problem} and \eqref{TS_dual_problem}.
	
	\begin{theorem}\label{thm_TS_primal_dual_relation}
		The following assertions hold:
		\begin{enumerate}[{\rm (i)}]
			\item The optimal values of problems \eqref{dc_primal_problem} and \eqref{TS_dual_problem} coincide, that is,
			\begin{equation}\label{TS_no_gap}
				\alpha=\inf_{v\in\operatorname{dom}h^*}
				\{h^*(v)-g_C^*(v)\}.
			\end{equation}
			In particular, $S_0^*=S^*$.
			
			\item For every $\varepsilon\geq 0$ and every $x\in S_\varepsilon$, one has
			\[
			\partial h(x)\subset S_\varepsilon^*.
			\]
			Moreover, for every $\bar x\in S$, one has
			\[
			\partial h(\bar x)\subset\partial g_C(\bar x)\cap S^*.
			\]
			In particular, $S^*$ is nonempty.
			
			\item For every $\varepsilon\geq 0$ and every $v\in S_\varepsilon^*$, one has
			\[
			\partial g_C^*(v)\subset S_\varepsilon.
			\]
			Moreover, for every $\bar v\in S^*$, one has
			\[
			\partial g_C^*(\bar v)\subset S\cap\partial h^*(\bar v).
			\]
		\end{enumerate}
	\end{theorem}
	
	\begin{proof}
		(i) Since $h$ is continuous and convex, by the Fenchel--Moreau theorem (see, e.g., \cite[Theorem 12.2]{r}), we have
		\begin{align*}
			\alpha
			&=\inf_{x\in\mathbb R^{nk}}\{g_C(x)-h(x)\}\\
			&=\inf_{x\in\mathbb R^{nk}}
			\inf_{v\in\operatorname{dom}h^*}
			\{g_C(x)-\langle v,x\rangle+h^*(v)\}\\
			&=\inf_{v\in\operatorname{dom}h^*}
			\left\{h^*(v)+\inf_{x\in\mathbb R^{nk}}
			\{g_C(x)-\langle v,x\rangle\}\right\}\\
			&=\inf_{v\in\operatorname{dom}h^*}
			\{h^*(v)-g_C^*(v)\}.
		\end{align*}
		This proves \eqref{TS_no_gap} and hence $S_0^*=S^*$.
		
		(ii) Fix any $\varepsilon\geq 0$, $x\in S_\varepsilon$ and $v\in\partial h(x)$. By the Fenchel--Young inequality and its equality condition (see, e.g., \cite[Theorem 23.5]{r}), we have
		\[
		h^*(v)=\langle v,x\rangle-h(x)
		\quad\text{and}\quad
		g_C^*(v)\geq\langle v,x\rangle-g_C(x).
		\]
		Consequently,
		\[
		h^*(v)-g_C^*(v)
		\leq g_C(x)-h(x)
		=f(x)
		\leq\alpha+\varepsilon.
		\]
		Thus $v\in S_\varepsilon^*$.
		
		If $x\in S$, then $f(x)=\alpha$. By (i), we obtain
		\[
		h^*(v)-g_C^*(v)=g_C(x)-h(x)=\alpha.
		\]
		This together with $h^*(v)=\langle v,x\rangle-h(x)$ implies that
		\[
		g_C^*(v)=\langle v,x\rangle-g_C(x).
		\]
		Hence $v\in\partial g_C(x)\cap S^*$. Since $S$ is nonempty and $h$ is finite and convex on $\mathbb R^{nk}$, it follows that $S^*$ is nonempty.
		
		(iii) Fix any $\varepsilon\geq 0$, $v\in S_\varepsilon^*$ and $x\in\partial g_C^*(v)$. Since $g_C$ is proper, lower semicontinuous and convex, we have $v\in\partial g_C(x)$ and hence
		\[
		g_C(x)+g_C^*(v)=\langle v,x\rangle.
		\]
		By the Fenchel--Young inequality, we have
		\[
		h(x)+h^*(v)\geq\langle v,x\rangle.
		\]
		Consequently,
		\[
		f(x)=g_C(x)-h(x)
		\leq h^*(v)-g_C^*(v)
		\leq\alpha+\varepsilon.
		\]
		Thus $x\in S_\varepsilon$.
		
		If $v\in S^*$, then $h^*(v)-g_C^*(v)=\alpha$, and hence
		\[
		\alpha\leq f(x)\leq h^*(v)-g_C^*(v)=\alpha.
		\]
		Therefore, $x\in S$ and
		\[
		h(x)+h^*(v)=g_C(x)+g_C^*(v)=\langle v,x\rangle.
		\]
		The latter equality implies that $x\in\partial h^*(v)$, which completes the proof.
	\end{proof}
	
	The inclusion in Theorem~\ref{thm_TS_primal_dual_relation}(iii) does not in itself assert that $\partial g_C^*(v)$ is nonempty for every approximate dual solution. Primal recovery from a given dual point requires the existence of such a subgradient. For exact solutions, however, assertions (ii) and (iii) imply
	\[
	S=\bigcup_{v\in S^*}\partial g_C^*(v).
	\]
	Indeed, for every $x\in S$, one may choose $v\in\partial h(x)\subset\partial g_C(x)\cap S^*$ and then use the Fenchel--Young equality to obtain $x\in\partial g_C^*(v)$.
	
	As a consequence of Theorem~\ref{thm_TS_primal_dual_relation}, the error bounds established in Section~\ref{sect3} yield the following estimate for primal solutions recovered from approximate dual solutions.
	
	\begin{corollary}\label{cor_dual_error_bound}
		Suppose that problem \eqref{problem_general_constraint} admits a H\"older error bound near the optimal value with constants $\kappa>0$, $\varepsilon_0>0$ and $\theta\in(0,1]$. Then, for every $v\in S_{\varepsilon_0}^*$ and every $x\in\partial g_C^*(v)$, one has
		\[
		d(x,S)\leq
		\kappa(h^*(v)-g_C^*(v)-\alpha)^\theta.
		\]
	\end{corollary}
	
	\begin{proof}
		Fix any $v\in S_{\varepsilon_0}^*$ and any $x\in\partial g_C^*(v)$. By the proof of Theorem~\ref{thm_TS_primal_dual_relation}(iii), we have
		\[
		0\leq f(x)-\alpha
		\leq h^*(v)-g_C^*(v)-\alpha
		\leq\varepsilon_0.
		\]
		The assertion follows directly from \eqref{holder_error_bound}.
	\end{proof}
	
\section{Proximal location--allocation algorithms}
\label{Sect5}
	The representation of the objective function as the minimum of finitely many convex functions provides a natural basis for developing proximal location--allocation algorithms. In this section, we propose two such algorithms and establish convergence of the entire sequence of iterates. We also investigate local optimality of their limits and finite termination in the polyhedral case.
	
	Throughout this section, we assume that $C^j$ is convex for every $j\in J$. Motivated by the location--allocation methods in \cite{Cooper1964,JiangEtAl2020} and the proximal minimization approach in \cite[Section 3]{FukushimaMine1981}, we use the partition representation established in Lemma~\ref{lemma_f10} to construct the proposed algorithms.

	\subsection{A proximal location--allocation algorithm}
	
	For every $x\in\mathbb R^{nk}$, put
	\begin{equation}\label{active_partition_set}
		\mathcal P(x)=\{P\in\mathcal P\mid f_P(x)=f(x)\}.
	\end{equation}
	By \eqref{f10}, $\mathcal P(x)$ is nonempty. Let $x_0\in C$ and let $\{\lambda_r\}$ be a sequence of positive numbers satisfying
	\begin{equation}\label{proximal_parameter_condition}
		0<\underline\lambda\leq\lambda_r\leq\overline\lambda<+\infty
		\quad\text{for every }r\geq 0.
	\end{equation}
	
	\begin{algorithm}[H]
		\caption{Proximal location--allocation algorithm}
		\label{alg_proximal_location_allocation}
		\begin{algorithmic}[1]
			\STATE Choose $x_0\in C$ and $\{\lambda_r\}$ satisfying \eqref{proximal_parameter_condition}. Set $r=0$.
			\REPEAT
			\STATE Choose $P_r\in\mathcal P(x_r)$.
			\STATE Compute
			\[
			x_{r+1}=\argmin_{x\in C}\left\{f_{P_r}(x)+\frac{\lambda_r}{2}\|x-x_r\|^2\right\}.
			\]
			\STATE Set $r=r+1$.
			\UNTIL{a prescribed stopping criterion is satisfied}
		\end{algorithmic}
	\end{algorithm}
	
	\begin{remark}\label{uniquesubproblem}
		Since $f_{P_r}$ is nonnegative, continuous and convex, the objective function of the proximal subproblem is continuous, strongly convex and coercive. As $C$ is nonempty, closed and convex, the subproblem admits a unique solution (see \cite[Remark~2.1 and Section~3.1]{Hoangtuy}). Moreover, a partition $P_r\in\mathcal P(x_r)$ can be constructed without enumerating~$\mathcal P$. Indeed, for each $i\in I$, choose $j_{r,i}\in\argmin_{j\in J}\rho_F(x_r^j-a^i)$ and put $I_{r,j}=\{i\in I\mid j_{r,i}=j\}$ for every $j\in J$. By the proof of Lemma~\ref{lemma_f10}, the partition $P_r=(I_{r,1},\ldots,I_{r,k})$ belongs to $\mathcal P(x_r)$.
	\end{remark}

	\subsection{An enhanced proximal location--allocation algorithm}
	
	Before presenting the enhanced algorithm, we recall the notion of a local solution.
	
	\begin{definition}
		A point $\bar x\in C$ is called a \textit{local solution} of problem \eqref{problem_general_constraint} if there exists $\delta>0$ such that
		\[
		f(\bar x)\le f(x)\quad\text{for all }x\in C\cap\mathbb B(\bar x;\delta).
		\]
	\end{definition}
	
	\begin{remark}
		A point at which Algorithm~\ref{alg_proximal_location_allocation} produces a zero proximal direction need not be a local solution of problem \eqref{problem_general_constraint}. For instance, with $n=1$, $m=k=2$, $A=\{0,2\}$, $F=[-1,1]$ and $C^1=C^2=\mathbb R$, the point $\bar x=(1,1)$ minimizes $f_P$ over $C$ for the active partition $P=(\{1,2\},\emptyset)$. Nevertheless, $f(1-t,1+t)=1-t<f(\bar x)$ for every $t\in(0,1)$. Hence, $\bar x$ is not a local solution of problem \eqref{problem_general_constraint}.
	\end{remark}
	
	The following proposition provides a characterization of
	local solutions in terms of active partitions; see also
	\cite[Proposition~5.2(d)]{DaoTam2019} for a general
	result on min-convex functions.

	\begin{proposition}\label{prop_allocation_local_optimality}
		A point $\bar x\in C$ is a local solution of problem \eqref{problem_general_constraint} if and only if it minimizes $f_P$ over $C$ for every $P\in\mathcal P(\bar x)$, or equivalently, $\alpha_P=f(\bar x)$ for every $P\in\mathcal P(\bar x)$.
	\end{proposition}
	
	\begin{proof}
		If $\bar x$ is a local solution, then, for every $P\in\mathcal P(\bar x)$ and every $x\in C$ sufficiently close to $\bar x$, we have $$f_P(x)\geq f(x)\geq f(\bar x)=f_P(\bar x).$$ By the convexity of $f_P$ and $C$, the point $\bar x$ minimizes $f_P$ over $C$.
		
		Conversely, suppose that $\bar x$ minimizes $f_P$ over $C$ for every $P\in\mathcal P(\bar x)$. For such partitions, $f_P(x)\geq f_P(\bar x)=f(\bar x)$ for all $x\in C$. For $P\notin\mathcal P(\bar x)$, we have $f_P(\bar x)>f(\bar x)$. By continuity and the finiteness of $\mathcal P$, the latter strict inequality persists in a neighborhood of $\bar x$ for all such $P$. Hence $$f(x)=\min_{P\in\mathcal P}f_P(x)\geq f(\bar x)$$ for every feasible $x$ sufficiently close to $\bar x$. The last equivalence follows from \eqref{f19}.
	\end{proof}
	
	To ensure convergence to a local solution, we allow the selection of nearly active partitions. For a fixed $\eta>0$, put
	\begin{equation}\label{near_active_partition_set}
		\mathcal P_\eta(x)=\{P\in\mathcal P\mid f_P(x)\leq f(x)+\eta\},
		\quad x\in C.
	\end{equation}
	For $P\in\mathcal P_\eta(x_r)$, define
	\begin{align}
		y_{r,P}&=\argmin_{x\in C}\left\{f_P(x)+\frac{\lambda_r}{2}\|x-x_r\|^2\right\},\label{enhanced_partition_subproblem}\\
		q_{r,P}&=f_P(y_{r,P})+\frac{\lambda_r}{2}\|y_{r,P}-x_r\|^2.\label{enhanced_partition_value}
	\end{align}
	Inspired by the line search strategies in \cite[Algorithm 2.1]{MineFukushima1981} and \cite[Section 3]{FukushimaMine1981}, we also allow an extrapolation step along the proximal direction.
	
	\begin{algorithm}[H]
		\caption{Enhanced proximal location--allocation algorithm}
		\label{alg_enhanced_proximal_allocation}
		\begin{algorithmic}[1]
			\STATE Choose $x_0\in C$, $\eta>0$, $\tau,\gamma\in(0,1)$, an integer $L\geq 0$ and $\{\lambda_r\}$ satisfying \eqref{proximal_parameter_condition}. Set $r=0$.
			\REPEAT
			\STATE Choose $P_r\in\argmin_{P\in\mathcal P_\eta(x_r)}q_{r,P}$.
			\STATE Set $y_r=y_{r,P_r}$ and $d_r=y_r-x_r$.
			\STATE If $d_r=0$, terminate.
			\STATE Choose the first $t_r$ in the ordered list
			\[
			1+\tau,\ 1+\tau\gamma,\ldots,1+\tau\gamma^L,\ 1
			\]
			satisfying $x_r+t_rd_r\in C$ and
			\[
			f(x_r+t_rd_r)\leq f(y_r)
			\]
			and
			\[
			f_{P_r}(x_r+t_rd_r)\leq f(x_r)-\frac{\lambda_r}{2}\|d_r\|^2.
			\]
			\STATE Set $x_{r+1}=x_r+t_rd_r$ and $r=r+1$.
			\UNTIL{a prescribed stopping criterion is satisfied}
		\end{algorithmic}
	\end{algorithm}
	
	The second algorithm may require solving several convex subproblems at each iteration. Its advantage is that it can overcome fixed points of the first algorithm that are not local solutions. The following analysis treats both algorithms simultaneously. For Algorithm~\ref{alg_proximal_location_allocation}, we use the notation $y_r=x_{r+1}$, $d_r=y_r-x_r$ and $t_r=1$. Since $f_{P_r}$ is finite-valued, continuous and convex and $C$ is nonempty, closed and convex, the function $f_{P_r}+\delta_C$ is proper, lower semicontinuous and convex. In both algorithms, the optimality condition for the proximal subproblem yields
	\begin{equation}\label{proximal_allocation_optimality}
		-\lambda_rd_r\in\partial(f_{P_r}+\delta_C)(y_r).
	\end{equation}
	For the theoretical analysis, we consider infinite sequences or exact termination with $d_r=0$; a numerical tolerance may be used in practice. For the first algorithm, the test $d_r=0$ is equivalent to $x_{r+1}=x_r$.
	
	\begin{proposition}\label{prop_proximal_allocation_descent}
		Both algorithms are well-defined. At every iteration for which $x_{r+1}$ is generated, we have
		\begin{equation}\label{enhanced_proximal_descent}
			f(x_{r+1})+\frac{\lambda_r}{2}\|d_r\|^2\leq f(x_r).
		\end{equation}
		For Algorithm~\ref{alg_proximal_location_allocation}, the following stronger estimate holds:
		\begin{equation}\label{proximal_allocation_descent}
			f(x_{r+1})+\lambda_r\|d_r\|^2\leq f(x_r).
		\end{equation}
		Moreover, for either algorithm, every iterate satisfies
		\[
		\|x_r^j\|\leq\max\left\{\|x_0^j\|,\;\max_{i\in I}\|a^i\|+\|F\|f(x_0)\right\}
		\quad\text{for every }j\in J.
		\]
	\end{proposition}
	\begin{proof}
		As shown in Remark~\ref{uniquesubproblem}, each proximal subproblem admits a unique solution. Moreover, since $\mathcal P(x_r)$ and $\mathcal P_\eta(x_r)$ are nonempty and finite, the partition selection in both algorithms is well-defined.
		
		For the first algorithm, by the optimality of $y_r$ and the fact that $P_r\in\mathcal P(x_r)$, we have
		\[
		f_{P_r}(y_r)+\frac{\lambda_r}{2}\|d_r\|^2\leq f_{P_r}(x_r)=f(x_r).
		\]
		For the second algorithm, choose any $Q_r\in\mathcal P(x_r)$. Since $\mathcal P(x_r)\subseteq\mathcal P_\eta(x_r)$, by the choice of $P_r$ and the definition of $q_{r,Q_r}$, we obtain
		\[
		f_{P_r}(y_r)+\frac{\lambda_r}{2}\|d_r\|^2=q_{r,P_r}\leq q_{r,Q_r}\leq f_{Q_r}(x_r)=f(x_r).
		\]
		Thus, in both cases, we have
		\begin{equation}\label{enhanced_proximal_estimate}
			f_{P_r}(y_r)+\frac{\lambda_r}{2}\|d_r\|^2\leq f(x_r).
		\end{equation}
		Since $x_r+d_r=y_r\in C$, it follows from \eqref{enhanced_proximal_estimate} that $t_r=1$ satisfies all the line search conditions of Algorithm~\ref{alg_enhanced_proximal_allocation}. Therefore, both algorithms are well-defined. By \eqref{f10}, \eqref{enhanced_proximal_estimate} and the line search rule, we have
		\[
		f(x_{r+1})\leq f_{P_r}(x_{r+1})\leq f(x_r)-\frac{\lambda_r}{2}\|d_r\|^2,
		\]
		which proves \eqref{enhanced_proximal_descent}.
		
		For the first algorithm, by \eqref{proximal_allocation_optimality} and the definition of the subdifferential, we have
		\[
		f_{P_r}(x_r)\geq f_{P_r}(y_r)+\langle-\lambda_rd_r,x_r-y_r\rangle=f_{P_r}(y_r)+\lambda_r\|d_r\|^2.
		\]
		Since $f_{P_r}(x_r)=f(x_r)$ and $y_r=x_{r+1}$, it follows that
		\[
		f(x_r)\geq f_{P_r}(x_{r+1})+\lambda_r\|d_r\|^2\geq f(x_{r+1})+\lambda_r\|d_r\|^2,
		\]
		which proves \eqref{proximal_allocation_descent}.
		
		We now establish the asserted bound on the iterates. Write $P_r=(I_{r,1},\ldots,I_{r,k})$ and fix any $j\in J$. If $I_{r,j}\ne\emptyset$, choose $i\in I_{r,j}$. By Lemma~\ref{lemmarho0}(vii), we have
		\[
		\|x_{r+1}^j-a^i\|\leq\|F\|\rho_F(x_{r+1}^j-a^i)\leq\|F\|f_{P_r}(x_{r+1})\leq\|F\|f(x_0).
		\]
		Consequently,
		\[
		\|x_{r+1}^j\|\leq\max_{i\in I}\|a^i\|+\|F\|f(x_0).
		\]
		If $I_{r,j}=\emptyset$, then $f_{P_r}$ is independent of $x^j$. By the product structure of $C$ and the optimality of $y_r$, we have
		\[
		y_r^j=\argmin_{u\in C^j}\frac{\lambda_r}{2}\|u-x_r^j\|^2=x_r^j.
		\]
		Since $x_{r+1}=x_r+t_rd_r$, it follows that $x_{r+1}^j=x_r^j$. Combining the two cases, we obtain
		\[
		\|x_{r+1}^j\|\leq\max\left\{\|x_r^j\|,\;\max_{i\in I}\|a^i\|+\|F\|f(x_0)\right\}.
		\]
		The asserted bound follows by induction.
	\end{proof}
	
	We are now in a position to establish the convergence of both algorithms and the local optimality of the limit obtained by the enhanced algorithm.
	
	\begin{theorem}\label{thm_proximal_allocation_convergence}\label{thm_enhanced_proximal_convergence}
		Let $\{x_r\}$ be an infinite sequence generated by either algorithm. Then $\{x_r\}$ converges to some $\bar x\in C$. Moreover, there exists $P\in\mathcal P(\bar x)$ such that
		\begin{equation}\label{proximal_allocation_limit}
			f(\bar x)=f_P(\bar x)=\alpha_P.
		\end{equation}
		If the sequence is generated by Algorithm~\ref{alg_enhanced_proximal_allocation}, then $\bar x$ is a local solution of problem \eqref{problem_general_constraint}. The same local optimality conclusion holds for its last iterate if that algorithm terminates with $d_r=0$.
	\end{theorem}
	\begin{proof}
		By Proposition~\ref{prop_proximal_allocation_descent}, the sequence $\{x_r\}$ is bounded and the sequence $\{f(x_r)\}$ is nonincreasing and bounded below by $\alpha$. Hence $f(x_r)\to\beta$ for some $\beta\geq\alpha$. Summing \eqref{enhanced_proximal_descent} and using \eqref{proximal_parameter_condition}, we obtain
		\begin{equation}\label{enhanced_summability}
			\sum_{r=0}^{\infty}\|d_r\|^2\leq\frac{2(f(x_0)-\alpha)}{\underline\lambda}.
		\end{equation}
		In particular, $d_r\to 0$. Let $\bar x$ be an accumulation point of $\{x_r\}$. By the closedness of $C$ and the continuity of $f$, we have $\bar x\in C$ and $f(\bar x)=\beta$. We claim that there exist $\delta>0$ and an integer $r_0\geq 0$ such that
		\begin{equation}\label{local_partition_minimality}
			\bar x\in\argmin\limits_{x\in C}f_{P_r}(x)
		\end{equation}
		whenever $r\geq r_0$ and $\|x_r-\bar x\|<\delta$. Otherwise, there exists a subsequence $\{x_{r_l}\}$ converging to $\bar x$ for which \eqref{local_partition_minimality} fails for every $l$. By the finiteness of $\mathcal P$, passing to a subsequence if necessary, we may assume that $P_{r_l}=P$ for every $l$. Since $d_{r_l}\to 0$ and $\{\lambda_r\}$ is bounded, we have
		\[
		y_{r_l}=x_{r_l}+d_{r_l}\to\bar x
		\quad\text{and}\quad
		-\lambda_{r_l}d_{r_l}\to 0.
		\]
		As $f_P+\delta_C$ is proper, lower semicontinuous and convex, by \eqref{proximal_allocation_optimality} and the closedness of the graph of the convex subdifferential (see \cite[Theorem 24.4]{r}), we obtain
		\[
		0\in\partial(f_P+\delta_C)(\bar x).
		\]
		Thus $\bar x$ minimizes $f_P$ over $C$, which contradicts the choice of the subsequence and establishes \eqref{local_partition_minimality}.
		
		Whenever $r\geq r_0$ and $\|x_r-\bar x\|<\delta$, it follows from \eqref{local_partition_minimality} that $0\in\partial(f_{P_r}+\delta_C)(\bar x)$. By~\eqref{proximal_allocation_optimality} and the monotonicity of the convex subdifferential (see \cite[Theorem 24.8]{r}), we have
		\[
		\langle-\lambda_rd_r,y_r-\bar x\rangle\geq 0.
		\]
		Since $\lambda_r>0$ and $y_r=x_r+d_r$, we obtain
		\[
		\langle d_r,x_r-\bar x\rangle\leq-\|d_r\|^2.
		\]
		Combining this inequality with $x_{r+1}=x_r+t_rd_r$ yields
		\begin{align}
			\|x_{r+1}-\bar x\|^2
			&=\|x_r-\bar x\|^2+2t_r\langle d_r,x_r-\bar x\rangle+t_r^2\|d_r\|^2\notag\\
			&\leq\|x_r-\bar x\|^2-t_r(2-t_r)\|d_r\|^2.\label{enhanced_fejer_estimate}
		\end{align}
		By construction, $1\leq t_r<2$. As $\bar x$ is an accumulation point of $\{x_r\}$, there exists $r_1\geq r_0$ such that $\|x_{r_1}-\bar x\|<\delta$. By induction, we deduce from \eqref{enhanced_fejer_estimate} that $\|x_r-\bar x\|<\delta$ for every $r\geq r_1$ and that \eqref{enhanced_fejer_estimate} holds for all such $r$. Thus the sequence $\{\|x_r-\bar x\|\}$ is eventually nonincreasing. Since it has a subsequence converging to zero, we conclude that $x_r\to\bar x$. By \eqref{f10} and \eqref{enhanced_proximal_estimate}, we have
		\[
		f(y_r)\leq f_{P_r}(y_r)\leq f(x_r).
		\]
		Since $y_r=x_r+d_r\to\bar x$ and $f(x_r)\to f(\bar x)=\beta$, it follows that $f_{P_r}(y_r)\to\beta$. By the finiteness of $\mathcal P$, there exist $P\in\mathcal P$ and a subsequence $\{r_l\}$ such that $P_{r_l}=P$ for every $l$. By the continuity of $f_P$, we have
		\[
		f_P(\bar x)=\lim_{l\to\infty}f_P(y_{r_l})=\beta=f(\bar x),
		\]
		which implies that $P\in\mathcal P(\bar x)$. Moreover, since $x_r\to\bar x$, it follows from \eqref{local_partition_minimality} that $\bar x$ minimizes $f_P$ over $C$. This proves \eqref{proximal_allocation_limit}.
		
		Now consider Algorithm~\ref{alg_enhanced_proximal_allocation}. Fix any $P\in\mathcal P(\bar x)$. Since $\eta>0$ and $f_P(x_r)-f(x_r)\to 0$, we have $P\in\mathcal P_\eta(x_r)$ for all sufficiently large $r$. By the choice of $P_r$ and the definition of $q_{r,P}$, for every $x\in C$ and every sufficiently large $r$, we have
		\[
		q_{r,P_r}\leq q_{r,P}\leq f_P(x)+\frac{\lambda_r}{2}\|x-x_r\|^2.
		\]
		Since $f(y_r)\leq q_{r,P_r}\leq f(x_r)$, we have $q_{r,P_r}\to f(\bar x)$. Using $\lambda_r\leq\overline\lambda$ and letting $r\to\infty$, we obtain
		\[
		f_P(\bar x)\leq f_P(x)+\frac{\overline\lambda}{2}\|x-\bar x\|^2
		\quad\text{for every }x\in C.
		\]
		Consequently, $\bar x$ minimizes the convex function
		\[
		x\mapsto f_P(x)+\delta_C(x)+\frac{\overline\lambda}{2}\|x-\bar x\|^2\quad\text{over }\mathbb R^{nk}.
		\]
		By the optimality condition and the sum rule for the convex subdifferential (see \cite[Theorems 23.8 and 27.4]{r}), we obtain
		$$0\in\partial(f_P+\delta_C)(\bar x).$$
		Thus $\bar x$ minimizes $f_P$ over $C$. As $P\in\mathcal P(\bar x)$ was chosen arbitrarily, Proposition~\ref{prop_allocation_local_optimality} gives the local optimality of $\bar x$.
		
		Finally, suppose that Algorithm~\ref{alg_enhanced_proximal_allocation} terminates with $d_r=0$. Then $y_r=x_r$ and, by \eqref{f10} and \eqref{enhanced_proximal_estimate}, we have
		\[
		f(x_r)\leq f_{P_r}(x_r)=q_{r,P_r}\leq f(x_r).
		\]
		For every $P\in\mathcal P(x_r)$, since $P\in\mathcal P_\eta(x_r)$, we have
		\[
		f(x_r)=q_{r,P_r}\leq q_{r,P}\leq f_P(x_r)=f(x_r).
		\]
		Thus $q_{r,P}=f_P(x_r)$, which implies that $x_r$ minimizes the function
		\[
		x\mapsto f_P(x)+\delta_C(x)+\frac{\lambda_r}{2}\|x-x_r\|^2
		\quad\text{over }\mathbb R^{nk}.\]
		Again, by the optimality condition and the sum rule for the convex subdifferential, we obtain $$0\in\partial(f_P+\delta_C)(x_r).$$ Hence $x_r$ minimizes $f_P$ over $C$ for every $P\in\mathcal P(x_r)$. Proposition~\ref{prop_allocation_local_optimality} again yields the local optimality of $x_r$.
	\end{proof}

	The following corollary provides a sufficient condition for either algorithm to converge to or terminate at a global solution.
	
	\begin{corollary}\label{cor_proximal_allocation_limit_values}
		Let $\bar x$ be the limit of an infinite sequence generated by either algorithm or its last iterate if the algorithm terminates with $d_r=0$. Then $f(\bar x)\in\{\alpha_P\mid P\in\mathcal P\}$. In particular, if
		\[
		f(x_0)<\inf\{\alpha_P\mid P\in\mathcal P,\ \alpha_P>\alpha\},
		\]
		where $\inf\emptyset=+\infty$, then $\bar x\in S$.
	\end{corollary}
	\begin{proof}
		For an infinite sequence, Theorem~\ref{thm_proximal_allocation_convergence} yields $f(\bar x)=\alpha_P$ for some $P\in\mathcal P$. If either algorithm terminates with $d_r=0$, then $y_r=x_r=\bar x$. By \eqref{f10} and \eqref{enhanced_proximal_estimate}, we have $f_{P_r}(\bar x)=f(\bar x)$. Moreover, \eqref{proximal_allocation_optimality} implies that $\bar x$ minimizes $f_{P_r}$ over $C$. Thus $f(\bar x)=\alpha_{P_r}$. In either case, by Proposition~\ref{prop_proximal_allocation_descent}, we have $\alpha\leq f(\bar x)\leq f(x_0)$. Thus the stated condition implies that $f(\bar x)=\alpha$, and hence $\bar x\in S$.
	\end{proof}
	
	The next theorem establishes finite termination of both algorithms in the polyhedral case under exact arithmetic.
	
	\begin{theorem}\label{thm_finite_convergence_polyhedral}
		Suppose that $F$ is a polytope and $C^j$ is a nonempty convex polyhedral set for every $j\in J$. If the stopping criterion for either algorithm is $d_r=0$, then the algorithm terminates after finitely many iterations. In particular, the last iterate of Algorithm~\ref{alg_enhanced_proximal_allocation} is a local solution of problem \eqref{problem_general_constraint}.
	\end{theorem}
	\begin{proof}
		For $P\in\mathcal P$, put
		\[
		M_P=\{x\in C\mid f_P(x)=\alpha_P\}.
		\]
		By \eqref{f19}, $M_P$ is nonempty. Since $F$ is a polytope and $0\in\operatorname{int}F$, the Minkowski function $\rho_F$ is polyhedral convex. Consequently, $f_P$ is polyhedral convex for every $P\in\mathcal P$. In particular, $f_P$ can be represented as the maximum of finitely many affine functions. Since
		\[
		M_P=\{x\in C\mid f_P(x)\leq\alpha_P\}
		\]
		and $C$ is polyhedral, Hoffman's error bound \cite{Hoffman1952} yields a constant $\kappa_P>0$ such that
		\[
		f_P(x)-\alpha_P\geq\kappa_P d(x,M_P)
		\quad\text{for every }x\in C.
		\]
		By the finiteness of $\mathcal P$, setting $\kappa=\min_{P\in\mathcal P}\kappa_P>0$, we obtain
		\begin{equation}\label{uniform_partition_error_bound}
			f_P(x)-\alpha_P\geq\kappa d(x,M_P)
			\quad\text{for every }x\in C,\ P\in\mathcal P.
		\end{equation}
		Suppose to the contrary that one of the algorithms generates an infinite sequence with $d_r\ne 0$ for every $r\geq 0$. Let $p_r$ be the Euclidean projection of $y_r$ onto $M_{P_r}$. By \eqref{proximal_allocation_optimality} and the definition of the subdifferential, we have
		\begin{align*}
			f_{P_r}(y_r)-\alpha_{P_r}
			&=f_{P_r}(y_r)-f_{P_r}(p_r)\\
			&\leq\lambda_r\langle d_r,p_r-y_r\rangle\\
			&\leq\lambda_r\|d_r\|d(y_r,M_{P_r}).
		\end{align*}
		Combining this inequality with \eqref{uniform_partition_error_bound}, we obtain
		\[
		\kappa d(y_r,M_{P_r})\leq\lambda_r\|d_r\|d(y_r,M_{P_r}).
		\]
		Hence $\lambda_r\|d_r\|\geq\kappa$ whenever $y_r\notin M_{P_r}$. Since $d_r\to 0$ by \eqref{enhanced_summability} and $\lambda_r\leq\overline\lambda$, we conclude that $y_r\in M_{P_r}$ for all sufficiently large $r$.
		
		Moreover, by the construction of both algorithms and \eqref{enhanced_proximal_estimate}, we have
		\[
		f(x_{r+1})\leq f(y_r)\leq f_{P_r}(y_r)\leq f(x_r).
		\]
		Since $f(x_r)\to\beta$ for some $\beta\geq\alpha$, it follows that $f_{P_r}(y_r)\to\beta$. As $y_r\in M_{P_r}$ for all sufficiently large $r$, we obtain $\alpha_{P_r}\to\beta$. Since $\alpha_{P_r}$ takes values in a finite set, we have $\alpha_{P_r}=\beta$ for all sufficiently large~$r$. Consequently, for all sufficiently large~$r$,
		\[
		\beta\leq f(x_{r+1})\leq f_{P_r}(y_r)=\alpha_{P_r}=\beta.
		\]
		Thus $f(x_r)=f(x_{r+1})=\beta$ for all sufficiently large $r$. By \eqref{enhanced_proximal_descent}, we obtain $d_r=0$ for all sufficiently large~$r$, a contradiction. The local optimality assertion follows from Theorem~\ref{thm_enhanced_proximal_convergence}.
	\end{proof}

	\begin{remark}
		The product structure of $C$ also facilitates the computation of the proximal subproblems. For $P\in\mathcal P$, $z\in C$ and $\lambda>0$, consider the problem
		\[
		\min_{x\in C}\left\{f_P(x)+\frac{\lambda}{2}\|x-z\|^2\right\}.
		\]
		Introducing a radius variable $t$, we can equivalently write this problem as
		\[
		\min\left\{t+\frac{\lambda}{2}\sum_{j\in J}\|x^j-z^j\|^2
		\mid x^j\in D_{P,j}(t)\ \text{for every }j\in J\right\}.
		\]
		Since $f_P(x)\geq\alpha_P$ for every $x\in C$ and $(f_P(z),z)$ is feasible for the reformulated problem, it suffices to consider $t\in[\alpha_P,f_P(z)]$. For every $t$ in this interval, the sets $D_{P,j}(t)$ are nonempty, closed and convex. Thus the proximal subproblem reduces to the scalar convex minimization problem
		\[
		\min_{t\in[\alpha_P,f_P(z)]}
		\left\{t+\frac{\lambda}{2}\sum_{j\in J}d^2(z^j,D_{P,j}(t))\right\}.
		\]
		If $\bar t$ is an optimal solution of this problem, then the unique solution $\bar x$ of the proximal subproblem is given by
		\[
		\bar x^j=\operatorname{proj}_{D_{P,j}(\bar t)}(z^j)
		\quad\text{for every }j\in J.
		\]
		The convexity of the scalar objective follows from the joint convexity of the feasible sets in $(t,x^j)$ and the convexity of the squared Euclidean norm. In particular, for Algorithm~\ref{alg_proximal_location_allocation}, the upper endpoint of the interval is $f(x_r)$, since $f_{P_r}(x_r)=f(x_r)$.
	\end{remark}
	
	The local optimality guarantee for the enhanced algorithm relies on exact minimization over all nearly active partitions. Restricting the search to an arbitrary subset of these partitions may reduce the computational cost but does not, in general, preserve this guarantee. The finite termination result also requires exact subproblem solutions and should not be interpreted as a guarantee of finite termination under an exact stopping test in floating-point computations.
	
	\section{Numerical experiments}\label{sect6}
	
	In this section, we report numerical experiments for Algorithm~\ref{alg_proximal_location_allocation} and Algorithm~\ref{alg_enhanced_proximal_allocation}, abbreviated as PLA and EPLA, respectively. We illustrate the behavior of both algorithms on small instances, investigate the influence of initialization and the proximal parameter on PLA and compare PLA and EPLA for two different gauges. We also examine the performance of PLA on larger instances with unbounded component constraint sets.
	
	\subsection{Implementation}
	
	In all experiments, we use a constant proximal parameter $\lambda_r=\lambda>0$. For PLA, $P_r$ is obtained by assigning each demand point to a nearest center with respect to $\rho_F(x_r^j-a^i)$, with ties resolved by choosing the smallest center index. For EPLA, all partitions in $\mathcal P_\eta(x_r)$ are enumerated by independently assigning each demand point $a^i$ to any center index $j$ satisfying $\rho_F(x_r^j-a^i)\leq f(x_r)+\eta$. We select a partition with the smallest value of $q_{r,P}$, breaking ties lexicographically in the assignment indices. We set $\eta=0.05$, $\tau=0.5$, $\gamma=0.5$ and $L=10$ and use the line search in Algorithm~\ref{alg_enhanced_proximal_allocation}.
	
	For PLA, we use the stopping criterion
	\begin{equation}\label{numerical_stopping_criterion}
		\|x_{r+1}-x_r\|\leq 10^{-8}.
	\end{equation}
	For EPLA, we terminate at $x_r$ when $\|d_r\|\leq 10^{-8}$. In both cases, the iteration limit is $2000$. The reported iteration counts include the final iteration at which the stopping criterion is satisfied. For EPLA, this final iteration does not update the iterate.
	
	For the numerical experiments reported below, we consider rectangular sets of the form
	\[
	F=\prod_{d=1}^n[-b_d,c_d],
	\]
	where $b_d,c_d>0$ for every $d=1,\ldots,n$. In this case,
	\[
	\rho_F(z)=\max_{1\leq d\leq n}
	\left\{\frac{z_d}{c_d},-\frac{z_d}{b_d}\right\}
	\quad\text{for every }z\in\mathbb R^n.
	\]
	
	The component constraint sets are chosen to be Cartesian products of closed intervals, some of which may be unbounded. Write
	\[
	C^j=\prod_{d=1}^n[\ell_d^j,u_d^j],
	\quad j\in J,
	\]
	where infinite endpoints are allowed.
	
	For each partition $P=(I_1,\ldots,I_k)\in\mathcal P$, each $j\in J$ with $I_j\ne\emptyset$ and each $d=1,\ldots,n$, put
	\[
	A_{P,j,d}^{-}=\min_{i\in I_j}a_d^i
	\quad\text{and}\quad
	A_{P,j,d}^{+}=\max_{i\in I_j}a_d^i.
	\]
	By \eqref{f8} and \eqref{f8_level}, we have
	\[
	D_{P,j}(t)=
	\prod_{d=1}^n
	\left[
	\max\{\ell_d^j,A_{P,j,d}^{+}-b_dt\},
	\min\{u_d^j,A_{P,j,d}^{-}+c_dt\}
	\right]
	\]
	for every $t\geq 0$ if $I_j\ne\emptyset$, while $D_{P,j}(t)=C^j$ if $I_j=\emptyset$.
	Here, an interval $[a,b]$ is understood to be empty whenever $a>b$. By requiring all the intervals in $D_{P,j}(t)$ to be nonempty, we obtain
	\begin{equation}\label{numerical_partition_optimal_value}
		\alpha_P=
		\max_{\substack{j\in J,\ I_j\ne\emptyset\\1\leq d\leq n}}
		\left\{
		0,\frac{A_{P,j,d}^{+}-A_{P,j,d}^{-}}{b_d+c_d},
		\frac{\ell_d^j-A_{P,j,d}^{-}}{c_d},
		\frac{A_{P,j,d}^{+}-u_d^j}{b_d}
		\right\}.
	\end{equation}
	Terms corresponding to infinite endpoints can be omitted.
	
	For any candidate partition $P$ at iteration $r$, the proximal subproblem reduces to
	\begin{equation}\label{numerical_scalar_subproblem}
		\min_{t\in[\alpha_P,f_P(x_r)]}
		\left\{
		t+\frac{\lambda}{2}\sum_{j\in J}d(x_r^j,D_{P,j}(t))^2
		\right\}.
	\end{equation}
	For PLA, the upper endpoint is $f(x_r)$ because $P=P_r\in\mathcal P(x_r)$. If $\widehat t_{r,P}$ is a solution of \eqref{numerical_scalar_subproblem}, then
	\[
	y_{r,P}^j=\operatorname{proj}_{D_{P,j}(\widehat t_{r,P})}(x_r^j)
	\quad\text{for every }j\in J,
	\]
	where $\operatorname{proj}_{\Omega}$ denotes the Euclidean projection onto a nonempty closed convex set $\Omega$. For PLA, $x_{r+1}=y_{r,P_r}$.
	
	Since $x_r\in C$, for $I_j\ne\emptyset$ and $t\in[\alpha_P,f_P(x_r)]$, we have
	\[
	d(x_r^j,D_{P,j}(t))^2
	=\sum_{d=1}^n\left[
	(A_{P,j,d}^{+}-b_dt-x_{r,d}^j)_+^2
	+(x_{r,d}^j-A_{P,j,d}^{-}-c_dt)_+^2
	\right],
	\]
	where $s_+=\max\{s,0\}$. If $I_j=\emptyset$, the distance is zero. Thus the scalar objective is convex and continuously differentiable on the interval, with one-sided derivatives at its endpoints. We check the endpoints and, when necessary, find a zero of the derivative using Brent's method with absolute and relative tolerances of $10^{-14}$. The projections are computed by clipping each coordinate to the corresponding interval. A tolerance of $10^{-12}$ is used in the feasibility, nearly active partition and line search tests to account for floating-point errors.
	
	The experiments were implemented in Python 3.12.16 using NumPy 2.3.5 and SciPy 1.17.0. Random samples are generated using \texttt{numpy.random.default\_rng} with the seeds specified below. Elapsed wall-clock times are measured using \texttt{time.perf\_counter} on a Linux x86-64 environment with an Intel Xeon Platinum 8573C processor and single-threaded BLAS. The reported times are in milliseconds and include partition selection, proximal subproblem solutions, line search when applicable and stopping tests, but exclude data generation and the separate enumeration used to compute exact optimal values. All runs satisfied their stopping criterion before reaching the iteration limit. The numerical stopping criteria are not exact optimality certificates; in particular, the local optimality and finite termination results of Section~\ref{Sect5} apply to the exact algorithms.
	
	\subsection{Illustrative examples}
	
	We first consider a simple example for which all the possible values $\alpha_P$, $P\in\mathcal P$, can be computed explicitly.
	
	\begin{example}\label{ex_numerical_initialization}
		Consider problem \eqref{problem_general_constraint} with $n=1$, $m=4$, $k=2$, $F=[-1,1]$, $C^1=C^2=\mathbb R$ and
		\[
		a^1=0,\quad a^2=4,\quad a^3=5,\quad a^4=9.
		\]
		By enumerating the partitions in $\mathcal P$ using \eqref{numerical_partition_optimal_value}, we obtain
		\[
		\{\alpha_P\mid P\in\mathcal P\}
		=\left\{2,\frac52,\frac92\right\}.
		\]
		Consequently, by \eqref{key5}, we have $\alpha=2$. Moreover,
		\[
		\inf\{\alpha_P\mid P\in\mathcal P,\ \alpha_P>\alpha\}
		=\frac52.
		\]
		
		We apply PLA with $\lambda=1$ and three different initial points. The results are reported in Table~\ref{tab_numerical_initialization}.
		
		\begin{table}[htbp]
			\centering
			\caption{Numerical results for Example~\ref{ex_numerical_initialization}.}
			\label{tab_numerical_initialization}
			\begin{tabular}{ccccc}
				\hline
				$x_0$ & $f(x_0)$ & Final point & Final value & Iterations\\
				\hline
				$(1.8,7.2)$ & $2.2$ & $(2,7)$ & $2.0$ & $2$\\
				$(0,6.5)$ & $2.5$ & $(0,6.5)$ & $2.5$ & $1$\\
				$(0,100)$ & $9.0$ & $(4.5,100)$ & $4.5$ & $6$\\
				\hline
			\end{tabular}
		\end{table}
		
		For the first initial point, we have
		\[
		f(x_0)<\inf\{\alpha_P\mid P\in\mathcal P,\ \alpha_P>\alpha\}.
		\]
		The final point $(2,7)$ attains $\alpha=2$, illustrating the initialization condition in Corollary~\ref{cor_proximal_allocation_limit_values}.
		
		For the second initial point, PLA remains at $(0,6.5)$, which is not a global solution of problem \eqref{problem_general_constraint}. This illustrates the dependence of the limiting point on the initialization.
		
		For the third initial point, the approximate solution set $S_{f(x_0)-\alpha}$ is unbounded. Nevertheless, the generated iterates remain bounded and reach $(4.5,100)$, illustrating Proposition~\ref{prop_proximal_allocation_descent}. In this case, the second center receives no demand point throughout the iterative process and hence remains unchanged.
		
		These observations illustrate the dependence of the final point on the initialization and the boundedness of the iterates even when the corresponding approximate solution set is unbounded.
	\end{example}
	
	\begin{example}\label{ex_numerical_escape}
		Consider $n=1$, $m=k=2$, $A=\{0,2\}$, $F=[-1,1]$, $C^1=C^2=\mathbb R$ and $x_0=(1,1)$. We apply PLA and EPLA with $\lambda=1$. As shown in Section~\ref{Sect5}, the point $x_0$ is a fixed point of PLA under the partition assigning both demand points to the first center, but it is not a local solution.
		
		With the specified tie-breaking rules, PLA terminates at $(1,1)$ after one iteration with objective value $1$. In contrast, EPLA generates $(0.25,1.75)$ and then $(0,2)$, with accepted step sizes $1.5$ and $1$, respectively. It terminates at the next iteration. The final objective value is zero, so EPLA reaches a global solution in this example.
		
		PLA and EPLA solve one and six proximal subproblems, respectively, including those solved at the stopping iteration. This example illustrates how the selection of nearly active partitions can enable EPLA to leave a fixed point of PLA that is not locally optimal.
	\end{example}
	
	\subsection{Influence of the proximal parameter}
	
	We next investigate the influence of the proximal parameter $\lambda$ on the behavior of PLA.
	
	Consider problem \eqref{problem_general_constraint} with $n=2$, $m=8$, $k=2$ and the demand points
	\[
	\begin{aligned}
		a^1&=(0.08,0.10), & a^2&=(0.13,0.78),\\
		a^3&=(0.35,0.38), & a^4&=(0.40,0.95),\\
		a^5&=(0.58,0.12), & a^6&=(0.72,0.66),\\
		a^7&=(0.93,0.22), & a^8&=(0.90,0.91).
	\end{aligned}
	\]
	The component constraint sets are given by
	\[
	C^1=[0,0.65]\times[0,1]
	\quad\text{and}\quad
	C^2=[0.35,1]\times[0,1].
	\]
	We consider two rectangular sets:
	\[
	F_1=[-1,1]^2
	\quad\text{and}\quad
	F_2=[-1,2]\times[-0.5,1].
	\]
	Note that $F_1$ is symmetric about the origin, while $F_2$ is not.
	
	For each rectangular set, the exact optimal value is computed by enumerating all the partitions in $\mathcal P$. The enumeration uses rational arithmetic in \eqref{numerical_partition_optimal_value}; the value of each of the $2^8$ partitions is also checked independently by solving the corresponding linear program. The corresponding values are
	\[
	\alpha=0.365\quad\text{for }F=F_1
	\]
	and
	\[
	\alpha=\frac{17}{60}\quad\text{for }F=F_2.
	\]
	
	We run PLA with
	\[
	\lambda\in\{0.1,1,10,100\}.
	\]
	For each value of $\lambda$, we use the same $30$ initial points independently sampled from the uniform distribution on $C$. The initial points are generated as a $30\times2\times2$ array using NumPy's random number generator with seed $2026$.
	
	The results are reported in Table~\ref{tab_numerical_proximal_parameter}, where Best, Mean and Std denote the smallest value, the mean and the population standard deviation of the final objective values, respectively. Iter denotes the mean number of iterations, Time denotes the mean elapsed time in milliseconds and Success denotes the number of runs whose final objective values differ from the exact optimal value by at most $10^{-7}$.
	
	\begin{table}[htbp]
		\centering
		\caption{Influence of the proximal parameter on the performance of PLA.}
		\label{tab_numerical_proximal_parameter}
		\small
		\begin{tabular}{ccrrrrrr}
			\hline
			Set & $\lambda$ & Best & Mean & Std & Iter & Success & Time (ms)\\
			\hline
			$F_1$ & $0.1$ & $0.3650$ & $0.4170$ & $0.0185$ & $2.00$ & $3/30$ & $0.337$\\
			$F_1$ & $1$ & $0.3650$ & $0.4170$ & $0.0185$ & $2.00$ & $3/30$ & $0.293$\\
			$F_1$ & $10$ & $0.3650$ & $0.4170$ & $0.0185$ & $4.13$ & $3/30$ & $0.633$\\
			$F_1$ & $100$ & $0.3650$ & $0.4170$ & $0.0185$ & $27.37$ & $3/30$ & $4.783$\\
			\hline
			$F_2$ & $0.1$ & $0.2833$ & $0.3433$ & $0.0843$ & $2.50$ & $18/30$ & $0.249$\\
			$F_2$ & $1$ & $0.2833$ & $0.3433$ & $0.0843$ & $2.53$ & $18/30$ & $0.250$\\
			$F_2$ & $10$ & $0.2833$ & $0.3433$ & $0.0843$ & $6.27$ & $18/30$ & $1.029$\\
			$F_2$ & $100$ & $0.2833$ & $0.3433$ & $0.0843$ & $49.20$ & $18/30$ & $9.106$\\
			\hline
		\end{tabular}
	\end{table}
	
	For both rectangular sets, the mean number of iterations is nondecreasing across the tested values of $\lambda$ and is considerably larger for $\lambda=100$. However, the reported statistics of the final objective values and the success counts remain unchanged. These observations indicate that the proximal parameter mainly affects the number of iterations in these experiments, while the initialization influences the final objective value.
	
	\subsection{Comparison of PLA and EPLA}
	
	We apply EPLA to the same eight-point instance with the same $30$ initial points and $\lambda=1$. The results are compared with those of PLA in Table~\ref{tab_numerical_algorithm_comparison}. Sub denotes the mean number of proximal subproblems solved, including those solved at the stopping iteration. Success has the same meaning as in Table~\ref{tab_numerical_proximal_parameter}.
	
	\begin{table}[htbp]
		\centering
		\caption{Comparison of PLA and EPLA for $\lambda=1$.}
		\label{tab_numerical_algorithm_comparison}
		\small
		\begin{tabular}{ccrrrrrr}
			\hline
			Set & Algorithm & Best & Mean & Std & Success & Sub & Time (ms)\\
			\hline
			$F_1$ & PLA & $0.3650$ & $0.4170$ & $0.0185$ & $3/30$ & $2.00$ & $0.293$\\
			$F_1$ & EPLA & $0.3650$ & $0.3967$ & $0.0284$ & $13/30$ & $62.30$ & $4.637$\\
			\hline
			$F_2$ & PLA & $0.2833$ & $0.3433$ & $0.0843$ & $18/30$ & $2.53$ & $0.250$\\
			$F_2$ & EPLA & $0.2833$ & $0.3087$ & $0.0680$ & $26/30$ & $39.30$ & $2.657$\\
			\hline
		\end{tabular}
	\end{table}
	
	For $F_1$, the number of successful runs increases from $3$ to $13$ when PLA is replaced by EPLA. For $F_2$, the corresponding numbers are $18$ and $26$. The mean final objective value is also smaller for EPLA in both cases. However, EPLA solves substantially more proximal subproblems and requires more computation time. These results illustrate the trade-off between the quality of the final solutions and the computational effort associated with the examination of nearly active partitions. They do not imply that EPLA always reaches a global solution.
	
	\subsection{Experiments with larger data sets}
	
	To illustrate the applicability of PLA to problems with a larger number of demand points, we consider problems in $\mathbb R^2$ with $k=3$ and
	\[
	m\in\{100,500,1000,5000\}.
	\]
	For each value of $m$, the demand points are independently sampled as an $m\times2$ array from the uniform distribution on $[0,1]^2$ using seed $2028+m$.
	
	We consider the component constraint sets
	\[
	\begin{aligned}
		C^1&=(-\infty,0.45]\times[0,1],\\
		C^2&=[0.2,0.8]\times[0,1],\\
		C^3&=[0.55,+\infty)\times[0,1].
	\end{aligned}
	\]
	Observe that $C^1$ and $C^3$ are unbounded, while $C^2$ is compact.
	
	For both rectangular sets $F_1$ and $F_2$ considered above, we apply PLA with $\lambda=1$. We use the same $30$ initial points generated independently and uniformly from $C\cap([0,1]^2)^3$ as a $30\times3\times2$ array using seed $2027$. Since the number of nearly active partitions may grow rapidly with $m$, we restrict these larger experiments to PLA. The results are presented in Table~\ref{tab_numerical_large_instances}.
	
	\begin{table}[htbp]
		\centering
		\caption{Performance of PLA on problems with different numbers of demand points.}
		\label{tab_numerical_large_instances}
		\small
		\begin{tabular}{crrrrrrr}
			\hline
			Set & $m$ & Best & Mean & Std & Mean iter & Max iter & Time (ms)\\
			\hline
			$F_1$ & $100$ & $0.4037$ & $0.4624$ & $0.0373$ & $2.37$ & $4$ & $0.490$\\
			$F_1$ & $500$ & $0.4568$ & $0.4996$ & $0.0268$ & $2.33$ & $4$ & $1.662$\\
			$F_1$ & $1000$ & $0.4743$ & $0.5054$ & $0.0237$ & $2.40$ & $3$ & $2.958$\\
			$F_1$ & $5000$ & $0.4950$ & $0.5120$ & $0.0219$ & $2.47$ & $3$ & $17.954$\\
			\hline
			$F_2$ & $100$ & $0.3158$ & $0.4481$ & $0.0852$ & $3.10$ & $7$ & $0.684$\\
			$F_2$ & $500$ & $0.3321$ & $0.4775$ & $0.0979$ & $3.87$ & $16$ & $2.606$\\
			$F_2$ & $1000$ & $0.3329$ & $0.4836$ & $0.0951$ & $4.17$ & $13$ & $5.307$\\
			$F_2$ & $5000$ & $0.3332$ & $0.5017$ & $0.0899$ & $5.03$ & $17$ & $32.323$\\
			\hline
		\end{tabular}
	\end{table}
	
	As shown in Table~\ref{tab_numerical_large_instances}, PLA satisfies the stopping criterion within a relatively small number of iterations for the tested instances. The reported mean elapsed times increase with $m$ for both rectangular sets, although the mean iteration counts remain small. These experiments also illustrate the applicability of the algorithm to problems with unbounded component constraint sets and asymmetric Minkowski functions.
	
	Since the exact optimal values are not computed for these larger instances, the reported final objective values should not be interpreted as global optimal values. Furthermore, the objective values associated with different rectangular sets correspond to different optimization problems and therefore should not be directly compared as measures of algorithmic performance.
	
	%%%%%%%%%%%%%%%%%%%%%%%%%%%%%%%%%%%%%%%%%%%%%%%%%%%%%%%%%%%
	%%%%%%%%%%%%%%%%%%%%%%%%%%%%%%%%%%%%%%%%%%%%%%%%%%%%%%%%%%%%%
	%%%%%%%%%%%%%%%%%%%%%%%%%%%%%%%%%%%%%%%%%%%%%%%%%%%%%%%%%%%%%%
	%%%%%%%%%%%%%%%%%%%%%%%%%%%%%%%%%%%%%%%%%%%%%%%%%%%%%%%%%%%

	\section{Concluding remarks}\label{conclu}
	
	In this paper, we have studied generalized $k$-center problems with product constraint sets, using Minkowski gauge functions to allow asymmetric and anisotropic service costs. The representation of the objective function as the minimum of finitely many convex functions associated with ordered partitions of the demand points has served as the basis for both the theoretical analysis and the numerical methods.
	
	For nonempty closed component constraint sets, we have established existence of solutions and obtained a product representation of the exact and approximate solution sets. For $k\geq 2$, the optimal values of problems with one center removed characterize compactness of the approximate solution sets. We have characterized uniqueness through the product representation of the exact solution set and shown that metric well-setness holds even when the solution set is unbounded and that Tykhonov well-posedness is equivalent to uniqueness of the solution. Under polyhedrality and semialgebraicity assumptions, linear and H\"older error bounds, respectively, hold near the optimal value. For convex component constraint sets, we have studied relations between the exact and approximate solutions of the primal and Toland--Singer dual problems.
	
	Two proximal location--allocation algorithms have been developed using the partition representation. We have proved whole-sequence convergence for both algorithms, local optimality of the limit of the enhanced algorithm and finite termination in the polyhedral case under exact arithmetic. The numerical experiments illustrate that the enhanced algorithm can leave a fixed point of the first algorithm that is not locally optimal. On the tested small instances, the enhanced algorithm reached the known optimal value within the prescribed numerical tolerance more frequently than the first algorithm, at the expense of solving more proximal subproblems. The first algorithm also satisfies the numerical stopping criterion within a small number of iterations on the tested larger instances. These observations do not constitute a general guarantee of global optimality.
	
	An important direction for further research is to reduce the computational cost of exploring nearly active partitions while retaining the local optimality guarantee. It would also be of interest to investigate convergence under inexact solutions of the proximal subproblems and to develop global optimality certificates suitable for larger instances.

	%\newpage
	%\printbibliography

\end{document}